\documentclass[11pt]{article}
\usepackage[T1]{fontenc}
\usepackage{lmodern}
\usepackage[margin=1.1in]{geometry}
\usepackage{amsmath,amssymb,amsthm,mathtools}
\usepackage{booktabs,enumitem,graphicx,microtype,xcolor}
\usepackage[section]{placeins}

\usepackage[colorlinks=true,allcolors=blue]{hyperref}
\newtheorem{theorem}{Theorem}[section]
\newtheorem{proposition}[theorem]{Proposition}
\newtheorem{lemma}[theorem]{Lemma}
\newtheorem{corollary}[theorem]{Corollary}
\newtheorem{assumption}[theorem]{Assumption}
\newtheorem{definition}[theorem]{Definition}
\theoremstyle{remark}

\newcommand{\R}{\mathbb R}
\newcommand{\E}{\mathbb E}
\newcommand{\Hcal}{\mathcal H}
\newcommand{\Ical}{\mathcal I}
\newcommand{\Cov}{\operatorname{Cov}}
\newcommand{\tr}{\operatorname{tr}}
\newcommand{\opnorm}[1]{\lVert#1\rVert_{\mathrm{op}}}
\newcommand{\dd}{\mathrm d}
\newcommand{\Id}{\mathbf I_d}
\newcommand{\Spd}{\mathbb S_{++}^d}
\newcommand{\sech}{\operatorname{sech}}

\title{Langevin versus Kalman--Langevin:\\
Fisher-information decay beyond quadratic targets}
\author{Ibrahim Ekren\thanks{Department of Mathematics, University of Michigan.
E-mail: \texttt{iekren@umich.edu}. Supported in part by NSF grant DMS-2406240.}
\and
Qi Feng\thanks{Department of Mathematics, Florida State University.
E-mail: \texttt{qfeng2@fsu.edu}. Supported in part by NSF grant DMS-2420029.}}
\date{}
\begin{document}
\maketitle

\begin{abstract}
We study Kalman--Langevin dynamics, whose diffusion matrix is the
covariance of the current probability density, establish their
well-posedness, and compare their convergence property at large time with that of ordinary
Langevin dynamics. For $\pi\propto e^{-U}$ with $U\in C^2(\R^d)$ and
$0<\alpha\Id\preceq\nabla^2U\preceq\beta\Id$, both the
covariance-weighted and the classical relative Fisher information decay
exponentially along Kalman--Langevin dynamics at an explicit rate
$2\mu(\Sigma_\pi)$, where
\[
\mu(\Sigma):=\inf_{x\in\R^d}
\lambda_{\min}\bigl(\Sigma^{1/2}\nabla^2U(x)\Sigma^{1/2}\bigr),
\qquad \Sigma_\pi=\Cov(\pi),
\]
is affine invariant and satisfies $\alpha/\beta\leq\mu(\Sigma_\pi)\leq1$.
Compared with the rate $2\alpha$ for ordinary Langevin, these
curvature-based guarantees favor Kalman--Langevin when $\beta<1$ and
ordinary Langevin when $\alpha>1$. In the regime $\alpha<1<\beta$,
particle experiments show that either dynamics can dominate the other depending on the initial distribution of the dynamics.
\end{abstract}


\section{Introduction}\label{sec:introduction}

The convergence of Langevin sampling can be limited by weak confinement
and anisotropy of the target \cite{BGL2014,GoodmanWeare2010}.
We study covariance adaptation through Kalman--Langevin dynamics and
derive an affine-invariant Fisher-information exponent for nonquadratic
targets. This exponent allows us to compare the convergence guarantees
of the two dynamics in the same coordinates and with the drift and
diffusion normalizations specified in their SDEs.

Let $\pi(x)=Z^{-1}e^{-U(x)}$ on $\R^d$, with $U\in C^2(\R^d)$ and
$0<\alpha\Id\preceq\nabla^2U(x)\preceq\beta\Id$.
The density of the ordinary Langevin diffusion satisfies the
Fokker--Planck equation
\begin{equation}\label{eq:intro-langevin-fp}
\partial_t q_t
=\nabla\cdot\left(q_t\nabla\log\frac{q_t}{\pi}\right).
\end{equation}
The Bakry--\'Emery estimate gives
\[
I(q_t\mid\pi)\leq e^{-2\alpha t}I(q_0\mid\pi),
\qquad
I(q\mid\pi):=\int_{\R^d}
\left|\nabla\log\frac q\pi\right|^2q\,\dd x,
\]
for finite initial Fisher information \cite{BGL2014}.
For a Gaussian target with covariance $\Sigma$, the sharp lower
Hessian bound is $\alpha=\lambda_{\min}(\Sigma^{-1})$.
Under ordinary Langevin, the Fisher decay exponent $2\alpha$ is
attained when the initial density is a nonzero translate of the
target in an eigendirection of $\Sigma^{-1}$ with eigenvalue $\alpha$.

A common approach to accelerating Langevin dynamics is to introduce
a nonreversible perturbation that preserves the target distribution
$\pi$. Spectral-gap comparisons were established in \cite{HHS2005},
and optimal linear nonreversible drifts for Gaussian targets were
constructed in \cite{LNP2013}. Related optimization problems were
studied in \cite{GuillinMonmarche2016,ZhangMarzoukSpiliopoulos2022}.
Asymptotic variance reduction provides a distinct performance criterion
\cite{ReyBelletSpiliopoulos2015,DuncanLelievrePavliotis2016}.
For nonreversible lifts, a lower bound of order
$\sqrt{t_{\mathrm{rel}}}$ on the relaxation time was established in
\cite{EberleLorler2024}. Enlarging the state space leads to underdamped
Langevin dynamics and Hamiltonian Monte Carlo, with convergence and
complexity benefits depending on the metric, parameter choices, and
discretization \cite{ChengEtAl2018,MaEtAl2021,CaoLuWang2023}.
Birth--death dynamics modify the geometry of the space of measures
to address multimodality \cite{LuLuNolen2019}.
Entropy and Fisher-information methods provide tools for analyzing
these mechanisms \cite{ArnoldErb2014,FengZuoLi2024}.

Another approach is to adapt the diffusion matrix to the geometry
of the target. For a prescribed continuous deterministic matrix path
satisfying $r\Id\preceq A_t\preceq R\Id$ on $[0,T]$, with
$0<r\leq R<\infty$, consider the preconditioned Langevin dynamics
\begin{equation}\label{eq:intro-preconditioned-sde}
\dd X_t^A=-A_t\nabla U(X_t^A)\,\dd t
+\sqrt{2A_t}\,\dd B_t,
\qquad X_0^A\sim p_0.
\end{equation}
Here, the diffusion matrix is $A_t$, appearing in the generator's
second-order term as $\tr(A_t\nabla^2 f)$.
These dynamics preserve $\pi$. For a constant preconditioner
$A_t\equiv A$, the curvature bound is determined by
$A^{1/2}\nabla^2U(x)A^{1/2}$.
This connects to manifold Langevin methods
\cite{GirolamiCalderhead2011}, preconditioner optimization
\cite{Titsias2023}, and optimization of the full diffusion coefficient
\cite{LPRSS2026}. Ensemble methods use a population of states to
estimate target geometry, with affine invariance as a guiding
principle \cite{GoodmanWeare2010,LeimkuhlerMatthewsWeare2018}.

Kalman--Langevin dynamics choose $A_t=\Sigma_t=\Cov(p_t)$,
making the diffusion matrix depend on the evolving density:
\begin{equation}\label{eq:intro-kalman-fp}
\partial_t p_t
=\nabla\cdot\left(p_t\Sigma_t
\nabla\log\frac{p_t}{\pi}\right).
\end{equation}
Each frozen generator is symmetric in $L^2(\pi)$, but the dependence
of $\Sigma_t$ on $p_t$ makes the evolution nonlinear.
The nonreversible drift perturbations discussed above preserve the
form of the entropy-dissipation identity, with dissipation given by
ordinary relative Fisher information. For Kalman--Langevin dynamics,
the dissipation is given by covariance-weighted relative Fisher
information:
\[
\frac{\dd}{\dd t}\Hcal(p_t\mid\pi)
=-I_{\Sigma_t}(p_t\mid\pi),
\qquad
I_\Sigma(p\mid\pi):=\int_{\R^d}
\left\langle\nabla\log\frac p\pi,
\Sigma\nabla\log\frac p\pi\right\rangle p\,\dd x.
\]
Differentiating this weighted Fisher information introduces a term
involving $\dot\Sigma_t$, coupling its decay to the evolution of
the covariance.

The Kalman--Wasserstein formulation yields exponential entropy
convergence under uniform convexity and a covariance lower bound
\cite{GHLS2020}; its ensemble Kalman origins are surveyed in
\cite{CalvelloReichStuart2025}.
The finite-ensemble drift correction that
preserves $\pi^{\otimes N}$ was identified in \cite{NuskenReich2019}. 
Affine covariance was established in \cite{GNR2020}, which also
studied the corrected finite-ensemble dynamics.
A mean-field limit for linear
inverse problems was proved in \cite{DingLi2021}. Uniform-in-time particle approximation for mean-field
Langevin dynamics of Kalman-Langevin type is studied in~\cite{BayraktarEkrenFengZhouInPreparation}.
A broader framework of affine-invariant Wasserstein and Stein
gradient flows was developed in \cite{CHHRS2026}.

For quadratic targets, Wasserstein stability and convergence with
a sharp uniform $W_2$ exponent of $1$ in our normalization were
established in \cite{CarrilloVaes2021}.
The covariance-modulated transport geometry and a decomposition
into moments and normalized shape were developed in \cite{BEHMS2025}.
For quadratic potentials with globally Lipschitz perturbations,
exponential entropy convergence and results on particle approximation
and time discretization were proved in \cite{RinghSharma2025}. 
At the finite-ensemble level, geometric ergodicity of the corrected
dynamics for $N\geq d+3$ was proved under a bounded Hessian and strong
convexity outside a compact set in \cite{TanChen2026}.
The same work also showed that direct Euler--Maruyama discretization
can diverge and analyzed a covariance-trace regularization.

We treat general nonquadratic targets whose potential satisfies
only uniform Hessian bounds and identify an equilibrium
Fisher-information decay exponent for the resulting nonlinear
mean-field equation. In this setting, we prove global well-posedness,
uniform covariance bounds, and exponential convergence in relative
entropy and $W_2$ for every initial density with finite relative
entropy. The Fisher decay exponent is determined by the normalized
equilibrium curvature
\[
\mu(\Sigma_\pi):=\inf_{x\in\R^d}
\lambda_{\min}\bigl(
\Sigma_\pi^{1/2}\nabla^2U(x)\Sigma_\pi^{1/2}\bigr),
\qquad \Sigma_\pi=\Cov(\pi).
\]
Specifically, Theorem~\ref{thm:main} gives
\begin{align*}
\limsup_{t\to\infty}\frac1t
\log I_{\Sigma_t}(p_t\mid\pi)
&\leq-2\mu(\Sigma_\pi),\\
\limsup_{t\to\infty}\frac1t
\log I(p_t\mid\pi)
&\leq-2\mu(\Sigma_\pi).
\end{align*}

This exponent is invariant under invertible affine transformations.
For $x=Ty+b$, define
$\widetilde U(y)=U(Ty+b)$ and
$\widetilde\pi(y)=|\det T|\pi(Ty+b)$.
Then
\[
\Sigma_{\widetilde\pi}\nabla^2\widetilde U(y)
=T^{-1}\Sigma_\pi\nabla^2U(Ty+b)T.
\]
Since $\Sigma H$ and $\Sigma^{1/2}H\Sigma^{1/2}$ have the same
spectrum for $\Sigma\succ0$, this similarity gives
$\mu_{\widetilde U}(\Sigma_{\widetilde\pi})
=\mu_U(\Sigma_\pi)$, where the subscripts indicate the potential.
The transformed density
$\widetilde p_t(y)=|\det T|p_t(Ty+b)$
again solves the Kalman--Langevin equation, with
$\widetilde\Sigma_t=T^{-1}\Sigma_tT^{-\top}$.
Moreover,
\[
I_{\widetilde\Sigma_t}(\widetilde p_t\mid\widetilde\pi)
=I_{\Sigma_t}(p_t\mid\pi).
\]
Thus $\mu(\Sigma_\pi)$ is the sharp uniform lower Hessian bound
of the transformed potential after centering and linearly rescaling
the target to have identity covariance.

Our well-posedness argument uses entropy contraction for
\eqref{eq:intro-preconditioned-sde}.
Under Assumption~\ref{ass:hessian},
we establish a unique strong
solution whenever $\Hcal(p_0\mid\pi)<\infty$ and the initial
variable is independent of the Brownian motion (see Lemma~\ref{lem:prescribed-mobility}).
Writing $q_t^A$ for its density, the same lemma gives
\[
\Hcal(q_t^A\mid\pi)
\leq e^{-2\alpha r(t-s)}\Hcal(q_s^A\mid\pi),
\qquad 0\leq s\leq t\leq T.
\]
Lemma~\ref{lem:entropy-covariance} converts this entropy bound
into uniform upper and strictly positive lower covariance bounds:
\[
\rho_-\Id\preceq\Cov(q_t^A)\preceq\rho_+\Id,
\]
where the constants depend only on $\alpha$, $\beta$, $d$,
and $\Hcal(p_0\mid\pi)$.
Consequently, the covariance map
$\Phi(A)_t:=\Cov(q_t^A)$ preserves the set of continuous matrix
paths satisfying these bounds and $A_0=\Cov(p_0)$.
We show that
$\Phi$ is a contraction for the exponentially weighted uniform metric
\[
d_\lambda(A,\widetilde A)
:=\sup_{0\leq t\leq T}
e^{-\lambda t}\opnorm{A_t-\widetilde A_t},
\]
provided $\lambda$ is sufficiently large (see the proof of Proposition~\ref{prop:wellposedness}).
Its fixed point $A_t=\Sigma_t=\Cov(p_t)$ gives the
Kalman--Langevin dynamics.
Applying this construction on every finite time interval yields
global existence and uniqueness.

We also show that the covariance
path is continuously differentiable, and hence locally absolutely
continuous, with a uniformly bounded derivative.
This regularity, together with the covariance bounds, allows us to
justify the entropy and weighted Fisher-information evolution
identities (see Corollary~\ref{cor:kl-chain-rules}).
In particular, the weighted Fisher information is finite and locally
absolutely continuous at positive times, even when its initial
value is infinite.

The main difficulty in estimating its decay is the additional term
involving $\dot\Sigma_t$ that arises from differentiating the
covariance weight.
Writing $F_t:=I_{\Sigma_t}(p_t\mid\pi)$, we 
 control this term through the following estimate (as shown in Lemma~\ref{lem:defect})
\[
\opnorm{\Sigma_t^{-1/2}\dot\Sigma_t\Sigma_t^{-1/2}}
\leq 2\sqrt{F_t}.
\]
Combining this bound with the weighted Fisher evolution formula
gives the closed differential inequality (Proposition~\ref{prop:closed}):
\[
\frac{\dd F_t}{\dd t}
\leq-2\bigl(\mu(\Sigma_t)-\sqrt{F_t}\bigr)F_t
\qquad\text{for almost every }t>0.
\]
This is the crucial estimate underlying the main theorem (Theorem~\ref{thm:main}).
Entropy dissipation and a barrier argument first yield exponential
Fisher decay after an explicit transient time.
The covariance-drift estimate then gives exponential convergence
of $\Sigma_t$ to $\Sigma_\pi$, making the curvature error
$\mu(\Sigma_t)-\mu(\Sigma_\pi)$ integrable in time.
Returning to the closed inequality yields the guaranteed exponent
$2\mu(\Sigma_\pi)$ for both the covariance-weighted and ordinary
relative Fisher information.

Comparisons under a common diffusion budget or accounting for
discretization cost \cite{Dalalyan2017} require separate analysis.
Our particle experiments illustrate finite-window decay of the empirical
mean error. Uniform-in-time particle approximation for degenerate
mean-field Langevin dynamics is studied
in~\cite{BayraktarEkrenFengZhouInPreparation}. For the time-discrete
Corrected Kalman-L scheme, quantifying how the mean error depends on
time, ensemble size, and step size remains a direction for future work.

The paper is organized as follows.
Section~\ref{sec:setting} introduces the setting, notation, and
assumptions, and states the well-posedness result.
Section~\ref{sec:main-results} presents the main convergence and
comparison results.
Section~\ref{sec:numerics} illustrates these results through
numerical experiments, and Section~\ref{sec:proofs} provides
the detailed proofs.

\section{Setting, notation, and assumptions}\label{sec:setting}

We write $|\cdot|$ for the Euclidean norm, $\opnorm{\cdot}$ for the operator norm, and $\|\cdot\|_F$ for the Frobenius norm. For symmetric matrices, $\preceq$ denotes the Loewner order, and $\Spd$ denotes the cone of symmetric positive-definite matrices. The space $\mathcal P_2(\R^d)$ consists of probability measures with finite second moment and is equipped with the quadratic Wasserstein distance $W_2$.

\begin{assumption}\label{ass:hessian}
The potential $U\in C^2(\R^d)$ satisfies
\begin{equation*}
0<\alpha\Id\preceq\nabla^2U(x)\preceq\beta\Id,
\qquad x\in\R^d,
\end{equation*}
for constants $0<\alpha\leq\beta<\infty$.
\end{assumption}

The target density is $\pi(x)=Z^{-1}e^{-U(x)}$ with normalizing
constant $Z=\int_{\R^d}e^{-U(x)}\,\dd x$.
For any probability density $p$ with finite second moment, define its
mean and covariance by
\begin{equation*}
m_p=\int_{\R^d}xp(x)\,\dd x,
\qquad
\Sigma_p=\Cov(p)
=\int_{\R^d}(x-m_p)(x-m_p)^\top p(x)\,\dd x.
\end{equation*}
In particular, $m_\pi$ and $\Sigma_\pi$ denote the mean and covariance
of the target.
For the Kalman--Langevin density $p_t$, we write $m_t=m_{p_t}$ and $\Sigma_t=\Sigma_{p_t}$.
The SDEs corresponding to \eqref{eq:intro-langevin-fp} and \eqref{eq:intro-kalman-fp} are
\begin{align}
\dd Y_t
&=-\nabla U(Y_t)\,\dd t+\sqrt2\,\dd B_t,
\label{eq:langevin-sde}\\
\dd X_t
&=-\Sigma_t\nabla U(X_t)\,\dd t+\sqrt{2\Sigma_t}\,\dd B_t,
\qquad \Sigma_t=\Cov(\mathcal L(X_t)).
\label{eq:kalman-sde}
\end{align}
The Brownian motions in these two equations need not be the same.
For a probability density $p$ and a matrix $\Sigma\in\Spd$, define the relative entropy by
\begin{align}
\Hcal(p\mid\pi)
&=\int_{\R^d}p\log\frac p\pi\,\dd x,
\label{eq:entropy}
\end{align}
and weighted relative Fisher information by
\begin{align}
I_\Sigma(p\mid\pi)
&=\int_{\R^d}
\left\langle\nabla\log\frac p\pi,
\Sigma\nabla\log\frac p\pi\right\rangle p\,\dd x.
\label{eq:weighted-fisher}
\end{align}

The ordinary relative Fisher information is
$I(p\mid\pi)=I_{\Id}(p\mid\pi)$. The two functionals satisfy
\begin{equation*}
\lambda_{\min}(\Sigma)I(p\mid\pi)
\leq I_\Sigma(p\mid\pi)
\leq\lambda_{\max}(\Sigma)I(p\mid\pi).
\end{equation*}
Under Assumption~\ref{ass:hessian}, the target satisfies the logarithmic Sobolev inequality and Talagrand inequality \cite{BGL2014,OttoVillani2000}:
\begin{equation}\label{eq:lsi-talagrand}
\Hcal(p\mid\pi)\leq\frac1{2\alpha}I(p\mid\pi),
\qquad
W_2(p,\pi)^2\leq\frac2\alpha\Hcal(p\mid\pi).
\end{equation}

We first establish global well-posedness and uniform covariance bounds for the Kalman--Langevin dynamics. The convergence estimates are presented in Theorem~\ref{thm:main}.

\begin{proposition}
\label{prop:wellposedness}
Suppose that Assumption~\ref{ass:hessian} holds, and let $p_0$ be a probability density with
$\Hcal_0:=\Hcal(p_0\mid\pi)<\infty$.
For every initial random variable $X_0$ with density $p_0$, independent of the driving Brownian motion, \eqref{eq:kalman-sde} has a unique global strong solution in the class with continuous $\mathcal P_2(\R^d)$ valued paths. Its density solves \eqref{eq:intro-kalman-fp} distributionally and has a positive density for every $t>0$.
Let $x_*$ be the minimizer of $U$, and define
\begin{align}
\rho_+&=\frac4\alpha
\left(\Hcal_0+\frac d2\log\frac{2\beta}{\alpha}\right),
&
\rho_-&=\frac{e^{-2\Hcal_0}}
{(e\beta)^d\rho_+^{d-1}}.
\label{eq:main-constants}
\end{align}
Then, for every $t\geq0$,
\begin{equation}\label{eq:unconditional-moment-band}
\int_{\R^d}|x-x_*|^2p_t(x)\,\dd x\leq\rho_+,
\qquad
\rho_-\Id\preceq\Sigma_t\preceq\rho_+\Id.
\end{equation}
The functions $m_t$ and $\Sigma_t$ are $C^1$ on $[0,\infty)$ and satisfy
\begin{align}
\frac{\dd m_t}{\dd t}
&=-\Sigma_t\E[\nabla U(X_t)],
\label{eq:unconditional-mean-ode}\\
\frac{\dd\Sigma_t}{\dd t}
&=2\Sigma_t-C_t\Sigma_t-\Sigma_tC_t^\top,
\qquad
C_t:=\E[(X_t-m_t)\nabla U(X_t)^\top].
\label{eq:unconditional-covariance-ode}
\end{align}
The relative entropy is continuous on $[0,\infty)$ and nonincreasing:
\begin{equation}\label{eq:unconditional-entropy-monotonicity}
\Hcal(p_t\mid\pi)\leq\Hcal(p_s\mid\pi)\leq\Hcal_0,
\qquad 0\leq s\leq t.
\end{equation}
\end{proposition}

\section{Main results}\label{sec:main-results}

In this section, we establish global convergence and Fisher-information decay, and then compare the resulting exponents with those of ordinary Langevin. We first define the normalized curvature. 

\begin{definition}\label{def:mu}
For $\Sigma\in\Spd$, define
\begin{equation}\label{eq:mu}
\mu(\Sigma)=\inf_{x\in\R^d}\lambda_{\min}
\bigl(\Sigma^{1/2}\nabla^2U(x)\Sigma^{1/2}\bigr).
\end{equation}
Equivalently, $\mu(\Sigma)$ is the largest constant $c$ such that
$\nabla^2U(x)\succeq c\Sigma^{-1}$ for every $x\in\R^d$.
\end{definition}

We prove the following convergence results for Kalman--Langevin dynamics whose proof is in Subsection \ref{ss:maintheoremproof}.
\begin{theorem}\label{thm:main}
Suppose that Assumption~\ref{ass:hessian} holds, and let $p_0$ be a probability density with
$\Hcal_0:=\Hcal(p_0\mid\pi)\in(0,\infty)$.
Let $p_t$ be the unique global Kalman--Langevin density given by Proposition~\ref{prop:wellposedness}, and let $\rho_\pm$ be the constants in \eqref{eq:main-constants}. Define $
c_0=\alpha\rho_-$, and $
\overline{I}=\left(\frac{c_0}{2}\right)^2$.
With $[r]_+=\max\{r,0\}$, set
\begin{equation}\label{eq:burnin}
t_*=
1+\frac1{2c_0}
\left[\log\frac{\Hcal_0}{\overline{I}}\right]_+.
\end{equation}
Then the following hold.
\begin{enumerate}[label=\textup{(\roman*)}]
\item For every $t\geq0$,
\begin{equation*}
\Hcal(p_t\mid\pi)\leq\Hcal_0e^{-2c_0t},
\qquad
W_2(p_t,\pi)\leq
\sqrt{\frac{2\Hcal_0}{\alpha}}\,e^{-c_0t}.
\end{equation*}
In particular, $m_t\to m_\pi$ and $\Sigma_t\to\Sigma_\pi$ as $t\to\infty$.

\item For every $t\geq t_*$,
\begin{align}
I_{\Sigma_t}(p_t\mid\pi)
&\leq\overline{I}\,e^{-c_0(t-t_*)},
\label{eq:transient-main}\\
I(p_t\mid\pi)
&\leq\frac{\overline{I}}{\rho_-}\,e^{-c_0(t-t_*)}.
\label{eq:transient-ordinary}
\end{align}

\item Let $K_0=\overline{I}
\exp\left(2+\frac{8\beta\rho_+}{c_0}\right).$
For every $t\geq t_*$,
\begin{equation}\label{eq:exact-exponent-bound}
I_{\Sigma_t}(p_t\mid\pi)
\leq K_0e^{-2\mu(\Sigma_\pi)(t-t_*)},
\qquad
I(p_t\mid\pi)
\leq\frac{K_0}{\rho_-}e^{-2\mu(\Sigma_\pi)(t-t_*)}.
\end{equation}
Consequently,
\begin{align*}
\limsup_{t\to\infty}\frac1t
\log I_{\Sigma_t}(p_t\mid\pi)
\leq-2\mu(\Sigma_\pi),\quad 
\limsup_{t\to\infty}\frac1t
\log I(p_t\mid\pi)\leq-2\mu(\Sigma_\pi).
\end{align*}
\end{enumerate}
\end{theorem}
Note that the constants depend on the initial density only through $\Hcal_0$.

Theorem~\ref{thm:main} easily leads to the following corollary that provides the convergence rates in $W_2$ and the average. 

\begin{corollary}
\label{cor:mean-error}
Under the hypotheses of Theorem~\ref{thm:main} we have
\begin{align*}
\limsup_{t\to\infty}\frac1t
\log\Hcal(p_t\mid\pi)
&\leq-2\mu(\Sigma_\pi),\\
\limsup_{t\to\infty}\frac1t
\log W_2(p_t,\pi)
&\leq-\mu(\Sigma_\pi),\\
\limsup_{t\to\infty}\frac1t
\log|m_t-m_\pi|
&\leq-\mu(\Sigma_\pi).
\end{align*}
\end{corollary}

\begin{proof}The first 2 inequalities are a consequence of Theorem \ref{thm:main} and \eqref{eq:lsi-talagrand}. The third inequality comes from the bound
\begin{equation*}
|m_p-m_\pi|
\leq W_2(p,\pi).
\end{equation*}
\end{proof}

We next compare the guaranteed Fisher decay exponents $2\alpha$ for
ordinary Langevin and $2\mu(\Sigma_\pi)$ for Kalman--Langevin.
Under Assumption~\ref{ass:hessian}, define the Fisher-information
matrix by
\[
\Ical(\pi)
:=\int\nabla\log\pi\,(\nabla\log\pi)^\top\pi\,\dd x.
\]
The Fisher-information identity and the Cram\'er--Rao and
Brascamp--Lieb covariance inequalities
\cite[Lemma~7 and Appendix~A]{ChewiPooladian2023} give
\begin{align}
\alpha\Id\preceq\Ical(\pi)
&=\int\nabla^2U\,\pi\,\dd x\preceq\beta\Id,
\label{eq:fisher-matrix-equilibrium}\\
\Ical(\pi)^{-1}
&\preceq\Sigma_\pi
\preceq\int(\nabla^2U)^{-1}\pi\,\dd x.
\label{eq:BL-linear}
\end{align}
In particular,
\begin{equation}\label{eq:covariance-equilibrium}
\frac1\beta\Id
\preceq\Ical(\pi)^{-1}
\preceq\Sigma_\pi
\preceq\frac1\alpha\Id.
\end{equation}
These inequalities allow us to prove the following comparison result.
\begin{proposition}\label{prop:comparison}
Under the hypotheses of Theorem~\ref{thm:main}, the guaranteed
Fisher decay exponents $2\mu(\Sigma_\pi)$ and $2\alpha$ satisfy the
following comparisons.
\begin{enumerate}[label=\textup{(\roman*)}]
\item If $\beta<1$, then
$\mu(\Sigma_\pi)\geq\alpha/\beta>\alpha$.
Both Fisher functionals along Kalman--Langevin have a guaranteed
decay exponent at least $2\alpha/\beta>2\alpha$.

\item If $\alpha>1$, then $\alpha>1\geq\mu(\Sigma_\pi)$, so the
guaranteed Fisher decay exponent for ordinary Langevin is larger.

\item If $\alpha<1<\beta$, either ordering of the guaranteed
Fisher decay exponents can occur.
\end{enumerate}
Moreover,
\[
\frac\alpha\beta\leq\mu(\Sigma_\pi)\leq1,
\]
and every nondegenerate Gaussian target attains the upper bound.
\end{proposition}

\begin{proof}
The lower Hessian bound and \eqref{eq:covariance-equilibrium} imply
\[
\mu(\Sigma_\pi)
\geq\alpha\lambda_{\min}(\Sigma_\pi)
\geq\frac\alpha\beta.
\]
By definition,
$\nabla^2U(x)\succeq\mu(\Sigma_\pi)\Sigma_\pi^{-1}$ for every
$x\in\R^d$. Applying the covariance bound for strongly
log-concave measures
\cite[Theorem~4(a)]{HillionJohnsonSaumard2019} therefore gives
\[
\Sigma_\pi\preceq\mu(\Sigma_\pi)^{-1}\Sigma_\pi,
\]
hence $\mu(\Sigma_\pi)\leq1$.
For a nondegenerate Gaussian target,
$\nabla^2U=\Sigma_\pi^{-1}$, so $\mu(\Sigma_\pi)=1$.
The comparisons in \textup{(i)} and \textup{(ii)} follow immediately.

To prove \textup{(iii)}, we construct a family whose sharp lower
Hessian bound remains fixed while its normalized equilibrium
curvature tends to zero.
Fix $0<a<1<b$ and consider
\[
U_\varepsilon(x_1,x_2)
=\tfrac12(ax_1^2+bx_2^2)+\varepsilon\log\cosh x_2,
\qquad \varepsilon\geq0.
\]
Since
\[
\nabla^2U_\varepsilon(x)
=\operatorname{diag}
\bigl(a,b+\varepsilon\sech^2x_2\bigr),
\]
the sharp Hessian bounds are $\alpha=a$ and $\beta=b+\varepsilon$.
Let $\pi_\varepsilon\propto e^{-U_\varepsilon}$, and denote the
variance of its second marginal by $V_\varepsilon$.
The target is a product measure, and the second marginal has
curvature bounded below by $b$. Thus
\[
\Sigma_{\pi_\varepsilon}
=\operatorname{diag}(a^{-1},V_\varepsilon),
\qquad V_\varepsilon\leq b^{-1}.
\]
Because $\sech^2x_2\to0$ as $|x_2|\to\infty$,
\[
\mu_{U_\varepsilon}(\Sigma_{\pi_\varepsilon})
=\min\{1,bV_\varepsilon\}
=bV_\varepsilon.
\]
At $\varepsilon=0$, we have $V_0=b^{-1}$ and hence
\[
\mu_{U_0}(\Sigma_{\pi_0})=1>a.
\]

It remains to show that $V_\varepsilon\to0$ as
$\varepsilon\to\infty$.
The second marginal is centered. Splitting its second moment
into $|x_2|\leq\delta$ and $|x_2|>\delta$ gives, for every
$\delta>0$,
\[
V_\varepsilon
\leq\delta^2+
\frac{\int_{\R}y^2e^{-by^2/2}\,\dd y}
{\int_{-\delta/2}^{\delta/2}e^{-by^2/2}\,\dd y}
e^{-\varepsilon(\log\cosh\delta-\log\cosh(\delta/2))}.
\]
Since $\log\cosh\delta>\log\cosh(\delta/2)$, letting
$\varepsilon\to\infty$ and then $\delta\downarrow0$ yields
$V_\varepsilon\to0$. Therefore
\[
\mu_{U_\varepsilon}(\Sigma_{\pi_\varepsilon})<a
\]
for sufficiently large $\varepsilon$, proving the opposite
ordering.
\end{proof}

\textbf{Exact Gaussian comparisons}.
In the following, we work with Gaussian targets and Gaussian initial densities, for which
both evolutions and their Fisher information can be computed explicitly.
Let
\[
U(x)=\frac12x^\top Ax,
\qquad A\in\Spd,
\]
and choose an orthonormal eigenbasis satisfying
$Av_i=a_iv_i$, with $0<a_1\leq\cdots\leq a_d$. Then
\[
\pi=\mathcal N(0,A^{-1}),\qquad
\Sigma_\pi=A^{-1},\qquad
\mu(\Sigma_\pi)=1,
\]
and the sharp Hessian bounds are $\alpha=a_1$ and $\beta=a_d$.

\begin{proposition}\label{prop:gaussian-comparison}
Let $
p_0=q_0=\mathcal N(m_0,A^{-1}),
m_0=\sum_i c_iv_i\ne0,$ 
and set $a_*:=\min\{a_i:c_i\ne0\}$. For every $t\geq0$, the
ordinary Langevin and Kalman--Langevin densities are
\[
\begin{aligned}
q_t&=\mathcal N\left(\sum_i c_ie^{-a_it}v_i,A^{-1}\right),\qquad
p_t=\mathcal N(e^{-t}m_0,A^{-1}).
\end{aligned}
\]
Their Fisher information satisfies
\begin{align*}
I(q_t\mid\pi)
=\sum_i a_i^2c_i^2e^{-2a_it},
\quad 
I(p_t\mid\pi)
=e^{-2t}\sum_i a_i^2c_i^2,
\quad 
I_{\Sigma_t}(p_t\mid\pi)
=e^{-2t}\sum_i a_ic_i^2.
\end{align*}
Thus the Fisher Information decay exponents are $2a_*$ for ordinary
Langevin and $2$ for both Fisher functionals along Kalman--Langevin.
For each $i$ with $c_i\ne0$, the mean component along $v_i$ has exact
decay exponent $a_i$ for ordinary Langevin and $1$ for Kalman--Langevin.
Consequently, Kalman--Langevin has faster mean decay in every excited
eigendirection if $a_d<1$, while ordinary Langevin has faster mean
decay in every excited eigendirection if $a_1>1$.
When $a_1<1<a_d$, the directional ordering depends on whether $a_i$
is below or above one; at $a_i=1$, the exponents coincide.
\end{proposition}

\begin{proof}
Both evolutions preserve Gaussianity. Ordinary Langevin preserves
the covariance $A^{-1}$, and its mean solves $\dot m=-Am$.
For Kalman--Langevin, the mean and covariance satisfy
\begin{equation}\label{eq:gaussian-covariance-equation}
\dot m_t=-\Sigma_tAm_t,\qquad
\dot\Sigma_t=2\Sigma_t-2\Sigma_tA\Sigma_t.
\end{equation}
Since the initial covariance is stationary,
$\Sigma_t=A^{-1}$ and $\dot m_t=-m_t$.
This gives the stated Gaussian densities.
For $\mathcal N(m,A^{-1})$ relative to $\pi$, the relative score is
the constant vector $Am$, so
\[
I(\mathcal N(m,A^{-1})\mid\pi)=m^\top A^2m,
\qquad
I_{A^{-1}}(\mathcal N(m,A^{-1})\mid\pi)=m^\top Am.
\]
Substitution gives the Fisher identities. Since all nonzero terms in
$I(q_t\mid\pi)$ have positive coefficients, its exact decay exponent is
$2a_*$. Both Kalman--Langevin Fisher functionals have exact exponent $2$.
Moreover, orthonormality gives
\[
v_i^\top m_{q_t}=c_i e^{-a_it},
\qquad
v_i^\top m_{p_t}=c_i e^{-t}.
\]
For $c_i\ne0$, these mean components therefore have exact decay
exponents $a_i$ and $1$, respectively. Kalman--Langevin has faster
decay when $a_i<1$, ordinary Langevin has faster decay when $a_i>1$,
and the components coincide when $a_i=1$.
Since $a_1\leq a_i\leq a_d$, the conditions $a_d<1$ and $a_1>1$
give the stated comparisons in every direction with a nonzero
initial mean component.
\end{proof}

\textbf{Inverse temperature comparison.}
We now extend the comparison to an arbitrary inverse temperature
$\gamma>0$. Let $\pi_\gamma=Z_\gamma^{-1}e^{-\gamma U}$ and consider
\begin{align}
\dd Y_t
&=-\nabla U(Y_t)\,\dd t+\sqrt{2/\gamma}\,\dd B_t,
\label{eq:gamma-langevin}\\
\dd X_t
&=-\Sigma_t\nabla U(X_t)\,\dd t
+\sqrt{2\Sigma_t/\gamma}\,\dd B_t,
\qquad \Sigma_t=\Cov(p_t),
\label{eq:gamma-kalman}
\end{align}
where $q_t$ and $p_t$ denote the respective densities.
We write $\mu_U$ for the normalized curvature computed from the
Hessian of $U$, so that
\[
\mu_{\gamma U}(\Sigma)=\gamma\mu_U(\Sigma).
\]

\begin{corollary}\label{cor:gamma-comparison}
Suppose that Assumption~\ref{ass:hessian} holds and
$\Hcal(p_0\mid\pi_\gamma)<\infty$.
Then \eqref{eq:gamma-kalman} has a unique global solution whose
covariance remains uniformly positive definite and bounded.
Moreover,
\begin{align}
\limsup_{t\to\infty}\frac1t
\log I_{\Sigma_t}(p_t\mid\pi_\gamma)
&\leq-2\mu_U(\Sigma_{\pi_\gamma}),
\label{eq:gamma-weighted}\\
\limsup_{t\to\infty}\frac1t
\log I(p_t\mid\pi_\gamma)
&\leq-2\mu_U(\Sigma_{\pi_\gamma}),
\label{eq:gamma-ordinary}
\end{align}
with
\begin{equation}\label{eq:gamma-curvature}
\frac{\alpha}{\gamma\beta}
\leq\mu_U(\Sigma_{\pi_\gamma})
\leq\frac1\gamma.
\end{equation}
For ordinary Langevin, if $I(q_0\mid\pi_\gamma)<\infty$, then
\[
I(q_t\mid\pi_\gamma)
\leq e^{-2\alpha t}I(q_0\mid\pi_\gamma),
\qquad t\geq0.
\]
Consequently, Kalman--Langevin has the larger guaranteed Fisher
exponent if $\gamma\beta<1$, while ordinary Langevin has the larger
guaranteed Fisher exponent if $\gamma\alpha>1$.
Among targets satisfying $\gamma\alpha<1<\gamma\beta$, either
ordering can occur.

For $U(x)=\frac12x^\top Ax$, let $Av_i=a_iv_i$ and take
\[
p_0=q_0=\mathcal N(cv_i,(\gamma A)^{-1}),
\qquad c\ne0.
\]
The exact Fisher exponents are $2a_i$ for ordinary Langevin and
$2/\gamma$ for Kalman--Langevin. The comparison therefore changes
at $a_i=1/\gamma$.
\end{corollary}

\begin{proof}
Set
\[
\widetilde X_s=X_{\gamma s},
\qquad
\widetilde Y_s=Y_{\gamma s},
\qquad
\widetilde\Sigma_s=\Sigma_{\gamma s}.
\]
Brownian scaling transforms both equations into their normalized
forms with potential $\widetilde U=\gamma U$, whose Hessian bounds
are $\gamma\alpha$ and $\gamma\beta$.
Proposition~\ref{prop:wellposedness} therefore gives global
well-posedness and the covariance bounds.

If $\Hcal(p_0\mid\pi_\gamma)=0$, then $p_0=\pi_\gamma$ and the
Kalman--Langevin solution is stationary, so
\eqref{eq:gamma-weighted} and \eqref{eq:gamma-ordinary} hold.
For positive initial entropy, Theorem~\ref{thm:main} gives the
guaranteed Fisher decay exponent $2\mu_{\gamma U}(\Sigma_{\pi_\gamma})$
in normalized time. Since $s=t/\gamma$, the guaranteed exponent in
the original time variable is
\[
\frac{2}{\gamma}\mu_{\gamma U}(\Sigma_{\pi_\gamma})
=2\mu_U(\Sigma_{\pi_\gamma}).
\]
Similarly, Proposition~\ref{prop:langevin-fisher} gives the ordinary
Langevin exponent $2\gamma\alpha/\gamma=2\alpha$.
Proposition~\ref{prop:comparison}, applied to
$\gamma U$, yields
\[
\frac{\alpha}{\beta}
\leq\mu_{\gamma U}(\Sigma_{\pi_\gamma})\leq1,
\]
which gives \eqref{eq:gamma-curvature} after division by $\gamma$.
The comparisons follow from the same proposition.

For the Gaussian initial density, both covariances remain equal
to $(\gamma A)^{-1}$. The means satisfy
\[
m_{q_t}=ce^{-a_it}v_i,
\qquad
m_{p_t}=ce^{-t/\gamma}v_i.
\]
The relative score is $\gamma A m$, so both the ordinary and
covariance-weighted Fisher information are quadratic in the mean.
This gives the stated exact Fisher exponents.
\end{proof}

\section{Numerical experiments}\label{sec:numerics}
In this section, we discretize the Langevin and Kalman--Langevin dynamics
defined in Section~\ref{sec:setting}.
We compare ordinary Langevin (Langevin) and Kalman--Langevin
(Kalman-L) through mean convergence and Fisher-information decay.
For the particle approximation, we use the finite-ensemble correction of
\cite[Eq.~(20)]{NuskenReich2019} (see also \cite{GNR2020}) and call the resulting algorithm
\emph{Corrected Kalman-L}.
Unless stated otherwise, the particle experiments start from
$\mathcal N((4,0),\mathbf I_2)$.
The targets are even, so $m_\pi=0$. Write
$\overline Y_n=N^{-1}\sum_{j=1}^N Y_n^j$ for the Langevin empirical mean.
For Corrected Kalman-L, the empirical mean and covariance are
\begin{equation}\label{eq:empirical-covariance}
\overline X_n=\frac1N\sum_{j=1}^NX_n^j,\qquad
C_n=\frac1N\sum_{j=1}^N
(X_n^j-\overline X_n)(X_n^j-\overline X_n)^\top.
\end{equation}
In dimension $d$, the Euler--Maruyama updates are
\begin{equation}\label{eq:EM}
\begin{aligned}
Y_{n+1}^j
&=Y_n^j-h\nabla U(Y_n^j)+\sqrt{2h}\,\xi_n^j,\\
X_{n+1}^j
&=X_n^j-hC_n\nabla U(X_n^j)
+\frac{(d+1)h}{N}(X_n^j-\overline X_n)
+\sqrt{2hC_n}\,\xi_n^j,
\end{aligned}
\end{equation}
where $Y_n^j$ and $X_n^j$ are the Langevin and Corrected Kalman-L
particles, respectively, and $\xi_n^j\sim\mathcal N(0,\mathbf I_d)$.
All experiments below are in dimension $d=2$.
Both methods start from the same initial ensemble and use the same
Gaussian increments. These increments are independent across particles
and time steps. Corrected Kalman-L recomputes its empirical covariance
at every step without regularization. The added drift is
$(d+1)(X_n^j-\overline X_n)/N$, consistent with the
covariance normalization $1/N$ in \eqref{eq:empirical-covariance}.
With this correction, $\pi^{\otimes N}$ is stationary for the continuous-time particle Fokker--Planck equation \cite[Lemma~2.3]{NuskenReich2019}.
The Euler step introduces a time-discretization error.
The correction vanishes as $N\to\infty$, and the particle system is
used as a finite-time approximation of the mean-field dynamics.

At time $t=nh$, the mean errors are $|\overline Y_n-m_\pi|$ for Langevin
and $|\overline X_n-m_\pi|$ for Corrected Kalman-L.
We average each error over four independent runs and compare both methods
on the same interval $[0,T]$, with the final time $T$ specified for each
case in Table~\ref{tab:nonquadratic-parameters}. Output times are spaced
by $0.02$. This comparison illustrates the mean convergence in
Corollary~\ref{cor:mean-error}.
We also repeat the calculation at $h/2$ with the same initial particles
and coupled Brownian increments.
Section~\ref{sec:main-results} gives the guaranteed Fisher exponents:
$2\alpha$ for Langevin and $2\mu(\Sigma_\pi)$ for Kalman-L.
We compare particle mean errors from two initial mean displacements and
compute Fisher information directly from the densities for one of these starts.
\subsection{Quadratic-plus-log-cosh targets}
Take $A=\operatorname{diag}(a_1,a_2)$ with $0<a_1\leq a_2$, and consider
\begin{equation}\label{eq:logcosh-potential}
U(x)=\tfrac12x^\top Ax+\varepsilon\sum_{i=1}^2\log\cosh x_i,
\qquad \varepsilon>0.
\end{equation}
Then
\[
\nabla U(x)=Ax+\varepsilon\tanh x,\qquad
\nabla^2U(x)=A+\varepsilon\operatorname{diag}
(\sech^2x_1,\sech^2x_2).
\]
The sharp Hessian bounds are
$\alpha=a_1$ and $\beta=a_2+\varepsilon$.
Since the Hessian is at least $A$ and tends to $A$ along $(r,r)$
as $r\to\infty$,
\begin{equation}\label{eq:logcosh-mu-exact}
\mu(\Sigma_\pi)
=\lambda_{\min}(\Sigma_\pi^{1/2}A\Sigma_\pi^{1/2}).
\end{equation}
The parameter values are listed in Table~\ref{tab:nonquadratic-parameters}.
Each target is a product of two one-dimensional densities.

In all four examples, $a_1<a_2$. The \emph{slow direction},
$e_1=(1,0)^\top$, corresponds to the smaller eigenvalue $a_1$ of $A$.
The \emph{fast direction}, $e_2=(0,1)^\top$, corresponds to its
larger eigenvalue $a_2$. These names refer to
ordinary Langevin for the quadratic part $x^\top Ax/2$, for which the
mean component along $e_i$ decays as $e^{-a_i t}$. For the four
targets considered here, $\Sigma_\pi=\operatorname{diag}(\sigma_1^2,\sigma_2^2)$
has the opposite ordering. The target variance is larger along $e_1$
and smaller along $e_2$.

The labels \emph{low curvature}, \emph{mixed curvature}, and
\emph{high curvature} mean $\beta<1$, $\alpha<1<\beta$, and
$\alpha>1$, respectively. For mixed-curvature targets, either method can have the larger
guaranteed Fisher exponent. We label a case ``Mixed, Kalman-L''
when $\mu(\Sigma_\pi)>\alpha$, and ``Mixed, Langevin'' when
$\alpha>\mu(\Sigma_\pi)$. These labels compare the theoretical
bounds; they do not assert which method converges faster for
every initial distribution.

\begin{table}[htbp]
\centering\small
\setlength{\tabcolsep}{4pt}
\caption{Parameters for the particle experiments. Both methods use the same final time $T$ in each row; each case is also computed at step $h/2$. Here $\mu=\mu(\Sigma_\pi)$.}
\label{tab:nonquadratic-parameters}
\begin{tabular}{@{}lccccccc@{}}
\toprule
Case & $(a_1,a_2)$ & $\varepsilon$ & $N$ & $h$ & $T$
& $(\alpha,\beta)$ & $\mu$\\
\midrule
\shortstack[l]{Low\\curvature} & $(0.25,0.65)$ & $0.20$ & $30{,}000$ & $0.005$ & $12$
& $(0.25,0.85)$ & $0.756247$\\
\shortstack[l]{Mixed\\curvature,\\Kalman-L} & $(0.5,2)$ & $0.10$ & $60{,}000$ & $0.0025$ & $8$
& $(0.5,2.1)$ & $0.910002$\\
\shortstack[l]{Mixed\\curvature,\\Langevin} & $(0.5,1.5)$ & $2.00$ & $30{,}000$ & $0.005$ & $6$
& $(0.5,3.5)$ & $0.262734$\\
\shortstack[l]{High\\curvature} & $(1.5,3)$ & $0.25$ & $30{,}000$ & $0.005$ & $6$
& $(1.5,3.25)$ & $0.896227$\\
\bottomrule
\end{tabular}
\end{table}

\begin{figure}[htbp]
\centering
\includegraphics[width=0.99\textwidth]{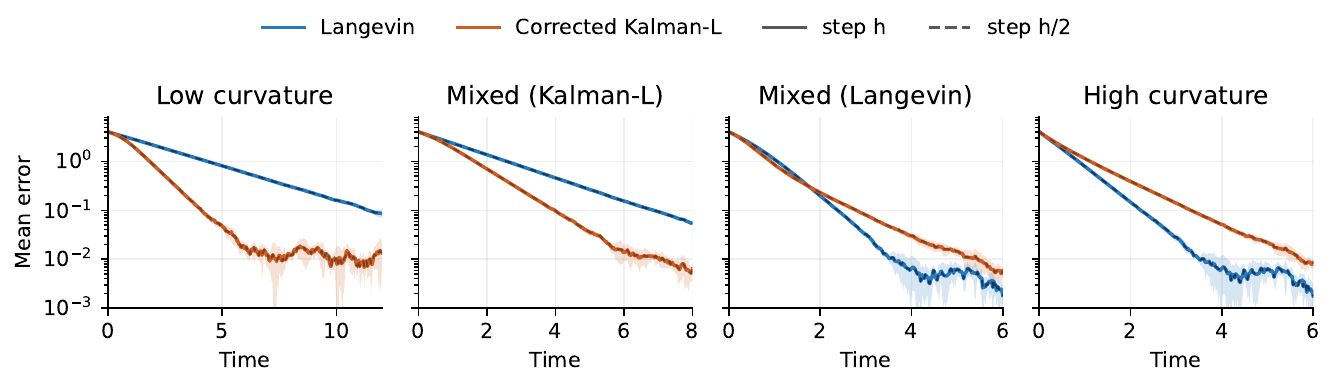}
\caption{Mean errors for Langevin and Corrected Kalman-L from an initial
mean displacement of $4e_1$ along the slow direction. Curves show each
method's mean error averaged over four runs. Solid and dashed curves
use steps $h$ and $h/2$, respectively. Shading shows the solid curves' means $\pm$ two standard errors. The full time intervals are shown,
including fluctuations near equilibrium.}
\label{fig:logcosh}
\end{figure}

We compute $\Sigma_\pi$ by Gauss--Hermite quadrature and obtain
$\mu=\mu(\Sigma_\pi)$ from \eqref{eq:logcosh-mu-exact}.
Figure~\ref{fig:logcosh} compares the mean errors for an initial
displacement along the slow direction. In each case both methods start
from $\mathcal N(4e_1,\mathbf I_2)$ and run to the same final time. At late times, finite-particle fluctuations can prevent
the measured error from continuing to decrease. The curves at $h/2$
provide a check on the effect of the time step.

\begin{figure}[htbp]
\centering
\includegraphics[width=0.99\textwidth]{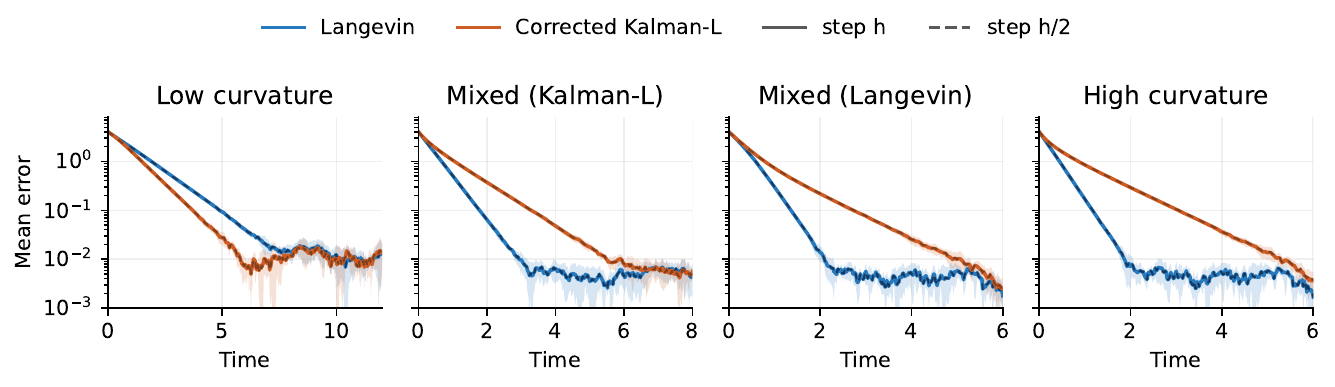}
\caption{Mean errors for Langevin and Corrected Kalman-L from an initial
mean displacement of $4e_2$ along the fast direction. The simulation
parameters are as in Figure~\ref{fig:logcosh}.}
\label{fig:logcosh-e2}
\end{figure}

\paragraph{Direction of the initial mean displacement.}
We repeat the experiment with the initial mean shifted along the fast
direction $e_2$ (Figure~\ref{fig:logcosh-e2}). Changing the initial
density from $\mathcal N(4e_1,\mathbf I_2)$ to
$\mathcal N(4e_2,\mathbf I_2)$ keeps the initial mean error equal to $4$
and the initial covariance equal to $\mathbf I_2$. All simulation
parameters are as in Table~\ref{tab:nonquadratic-parameters}.
In table order, the target variances $(\sigma_1^2,\sigma_2^2)$ along
the slow and fast directions are $(3.02,1.32)$, $(1.82,0.48)$,
$(0.53,0.33)$, and $(0.60,0.31)$.

For each target, start, and method, we fit a straight line to the logarithm
of the four-run average mean error as a function of time. The fit uses all
recorded times from the first coarse-step average below $1$ through the first
below $0.1$. We report the negative least-squares slope and use the same
interval for the half-step fit. For the coarse
step, the fitted rates for Corrected Kalman-L range from
$0.99$ to $1.19$ and differ by less than $3\%$ between the two
initial directions in each case.  For Langevin, shifting the initial mean
along the fast direction gives a fitted rate $1.7$ to $3.9$ times
that for the slow direction.
Corrected Kalman-L has faster fitted mean decay from both starts
in the low-curvature case, whereas Langevin is faster from both
starts in the mixed-curvature, Langevin case and the high-curvature
case. In the mixed-curvature, Kalman-L case, Corrected Kalman-L
is faster for a shift along the slow direction and Langevin is faster
for a shift along the fast direction.
These comparisons concern the fitted time intervals.

The mean-field time changes in \eqref{eq:product-density-clocks} below
help interpret these observations. Each Kalman-L marginal follows
the corresponding Langevin evolution with its clock speed given
by its current variance. This speed approaches the target variance
$\sigma_i^2$, multiplying any existing marginal asymptotic
mean-decay exponent by $\sigma_i^2$. The comparison therefore
depends on the direction of the initial mean displacement and
the scale of the target.

\paragraph{Fisher-information decay.}
We use the mixed-curvature target with $A=\operatorname{diag}(0.5,2)$
and $\varepsilon=0.1$. Both dynamics start from
$\mathcal N(4e_1,\mathbf I_2)$, with the mean displaced along the slow
direction. We compute Fisher information directly
from the Langevin density $q_t$ and the mean-field Kalman-L density $p_t$.

Both the target and the initial density factor over the two coordinates.
Let $r_i(\tau,\cdot)$ be the density of the one-dimensional Langevin
diffusion with potential $V_i(x)=a_ix^2/2+0.1\log\cosh x$.
Its initial density is $\mathcal N(4,1)$ for $i=1$ and $\mathcal N(0,1)$
for $i=2$. Write $\pi_i\propto e^{-V_i}$ and let $s_i(\tau)$ denote
the variance of $r_i(\tau,\cdot)$.

For Langevin, both marginals evolve at the same time $t$. For Kalman-L,
the covariance of a product density is diagonal, so each marginal
satisfies the same one-dimensional Fokker--Planck equation multiplied
by its current variance. Thus
\begin{align}\label{eq:product-density-clocks}
q_t(x)=\prod_{i=1}^2 r_i(t,x_i),\qquad
p_t(x)=\prod_{i=1}^2 r_i(\tau_i(t),x_i),\quad \text{with}\quad 
\dot\tau_i(t)=s_i(\tau_i(t)),\qquad \tau_i(0)=0.
\end{align}
Let $J_i(\tau)=I(r_i(\tau,\cdot)\mid\pi_i)$. For a product density,
ordinary Fisher information is the sum of the marginal contributions.
Weighting by $\Sigma_t$ multiplies each contribution by the corresponding
marginal variance. Hence
\begin{equation}\label{eq:product-density-fisher}
I(q_t\mid\pi)=\sum_{i=1}^2 J_i(t),\quad
I(p_t\mid\pi)=\sum_{i=1}^2 J_i(\tau_i(t)),\quad
I_{\Sigma_t}(p_t\mid\pi)=\sum_{i=1}^2 s_i(\tau_i(t))J_i(\tau_i(t)).
\end{equation}

We solve the two marginal equations on $[-15,15]$ with a finite-volume
scheme that preserves the discrete target, using zero boundary flux,
grid spacing $\Delta x=0.015$, and implicit Euler step
$\Delta\tau=0.00125$. We evaluate $J_i$ by spatial differences of
$\sqrt{r_i/\pi_i}$. To recover $\tau_i(t)$, we integrate
$t_i(\tau)=\int_0^\tau s_i(u)^{-1}\,\dd u$ by the trapezoidal rule
and invert by linear interpolation. 

\begin{figure}[htbp]
\centering
\includegraphics[width=0.98\textwidth]{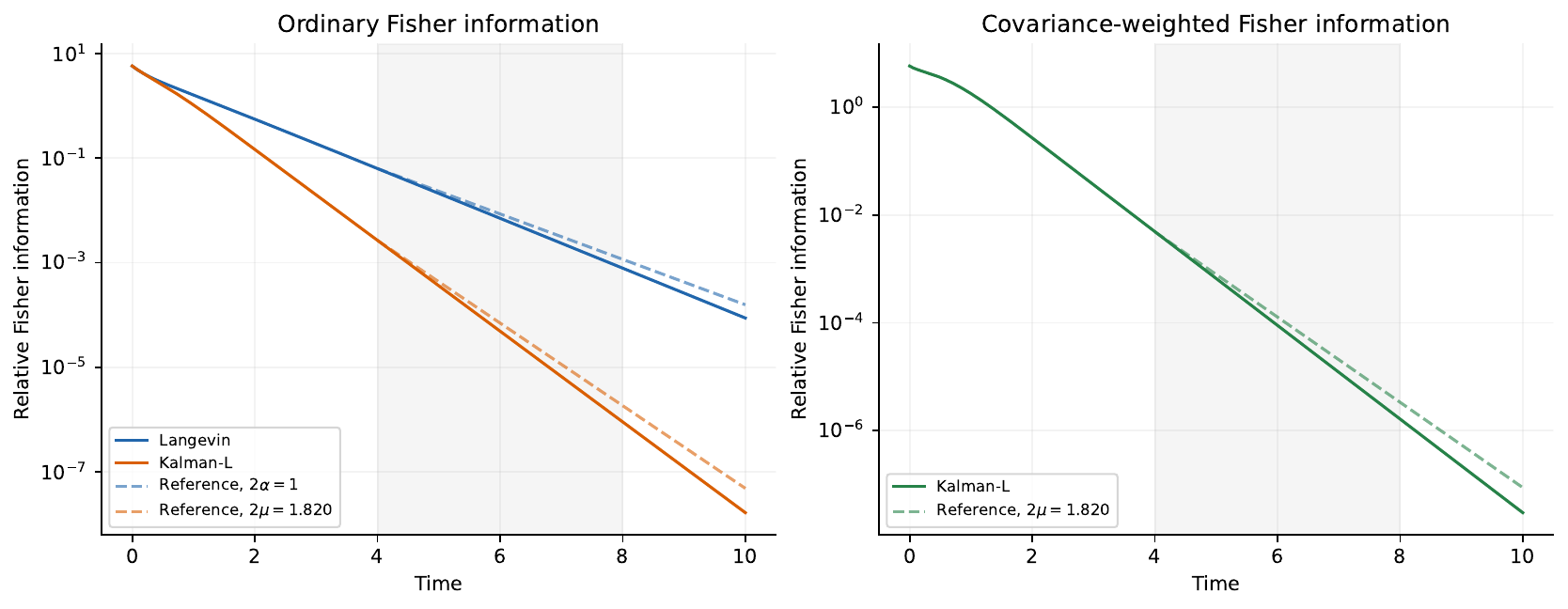}
\caption{Fisher information for the product log-cosh target with
$A=\operatorname{diag}(0.5,2)$ and $\varepsilon=0.1$.
The left panel compares ordinary Fisher information for Langevin and
Kalman-L. The right panel shows covariance-weighted Fisher information
for Kalman-L. Shading marks the fitting interval $[4,8]$. The dashed
reference curves are proportional to $e^{-2\alpha t}$ for Langevin
and $e^{-2\mu(\Sigma_\pi)t}$ for Kalman-L, with their heights matched
to the corresponding Fisher curves at $t=4$.}
\label{fig:nonquadratic-fisher}
\end{figure}

Figure~\ref{fig:nonquadratic-fisher} shows Fisher-information decay on
$[0,10]$. The left panel compares ordinary Fisher information for
Langevin and Kalman-L. The right panel shows covariance-weighted
Fisher information for Kalman-L. Over the shaded interval in Figure~\ref{fig:nonquadratic-fisher},
the negative least-squares slopes of the log Fisher curves are
approximately $1.10$ for Langevin and $2.00$ for both Kalman-L
functionals. For comparison, the theoretical lower bounds on the
asymptotic decay rates are $2\alpha=1$ for Langevin and
$2\mu(\Sigma_\pi)\approx1.82$ for Kalman-L.

\section{Proofs}\label{sec:proofs}

\subsection{Proofs of Section \ref{sec:setting}}
Before proving the Proposition~\ref{prop:wellposedness} we need the following lemma. Recall that $0<\alpha\Id\preceq\nabla^2U(x)\preceq\beta\Id$. 
\begin{lemma}\label{lem:entropy-covariance}
Suppose that Assumption~\ref{ass:hessian} holds. Let $x_*$ be the unique minimizer of $U$, and let
$p$ be a probability density with $\Hcal(p\mid\pi)<\infty$. For
$0<\eta<\alpha/2$, define
\begin{align}
M_\eta&=\int e^{\eta|x-x_*|^2}\pi(x)\,\dd x,
&R^2_{p,\eta}&=\frac{\Hcal(p\mid\pi)+\log M_\eta}{\eta},
\label{eq:R-entropy}\\
\Delta_p&=(2\pi e)^{-d}\pi(x_*)^{-2}e^{-2\Hcal(p\mid\pi)}.
\label{eq:Delta-entropy}
\end{align}
Then $M_\eta<\infty$, $p$ has finite second moment, and
\begin{equation}\label{eq:entropy-covariance-bounds}
\frac{\Delta_p}{(R^2_{p,\eta})^{d-1}}\Id\preceq\Cov(p)\preceq R^2_{p,\eta}\Id.
\end{equation}
\end{lemma}
\begin{proof}
According to the Hessian bounds in Assumption~\ref{ass:hessian} and $\nabla U(x_*)=0$, we have
\begin{equation}\label{eq:gaussian-envelopes}
\frac\alpha2|x-x_*|^2\leq U(x)-U(x_*)
\leq\frac\beta2|x-x_*|^2.
\end{equation}
The lower bound implies $M_\eta<\infty$. Define the probability density
\[
q_\eta(x)
=\frac{e^{\eta|x-x_*|^2}\pi(x)}{M_\eta}.
\]
The elementary inequality
$a\log(a/b)\geq a-b$, valid for $a\geq0$ and $b>0$,
gives
\[
p(x)\log\frac{p(x)}{q_\eta(x)}
\geq p(x)-q_\eta(x).
\]
Expanding the logarithm pointwise and rearranging yields
\[
\eta|x-x_*|^2p(x)
\leq
p(x)\log\frac{p(x)}{\pi(x)}
+(\log M_\eta-1)p(x)+q_\eta(x).
\]
The right-hand side is integrable: indeed,
$\Hcal(p\mid\pi)<\infty$, and the negative part of
$p\log(p/\pi)$ is bounded by $\pi/e$.
Since the left-hand side is nonnegative, integration
establishes both finiteness of the second moment and
\begin{equation}\label{eq:second-moment-bound}
\int|x-x_*|^2p(x)\,\dd x
\leq
\frac{\Hcal(p\mid\pi)+\log M_\eta}{\eta}
=R^2_{p,\eta}.
\end{equation}
Write $h(p)=-\int p\log p\,\dd x$. By the second-moment bound and
\eqref{eq:gaussian-envelopes}, $\log\pi$ is integrable under $p$, and
\[
h(p)=-\Hcal(p\mid\pi)-\int p\log\pi\,\dd x
\geq-\Hcal(p\mid\pi)-\log\pi(x_*).
\]
For $\varepsilon>0$, let $q_\varepsilon$ be the Gaussian density with mean $m_p$ and covariance
$\Cov(p)+\varepsilon\Id$.
Nonnegativity of relative entropy gives
\begin{align*}
h(p)
&\leq
\frac12\log\bigl((2\pi)^d
\det(\Cov(p)+\varepsilon\Id)\bigr)
+\frac12\tr\bigl(
(\Cov(p)+\varepsilon\Id)^{-1}\Cov(p)\bigr)\\
&\leq
\frac12\log\bigl((2\pi e)^d
\det(\Cov(p)+\varepsilon\Id)\bigr).
\end{align*}
Combining the two entropy bounds yields
\[
\det(\Cov(p)+\varepsilon\Id)
\geq (2\pi e)^{-d}e^{2h(p)}
\geq (2\pi e)^{-d}\pi(x_*)^{-2}
      e^{-2\Hcal(p\mid\pi)}
=\Delta_p.
\]
Letting $\varepsilon\downarrow0$ gives
$\det\Cov(p)\geq\Delta_p>0$.
Since every covariance eigenvalue is at most $R^2_{p,\eta}$,
\[
\Delta_p
\leq\det\Cov(p)
\leq\lambda_{\min}(\Cov(p))(R^2_{p,\eta})^{d-1}.
\]
Therefore
\[
\Cov(p)\succeq
\frac{\Delta_p}{(R^2_{p,\eta})^{d-1}}\Id.
\]
\end{proof}

One of the main issues in the proof of Proposition~\ref{prop:wellposedness} is the fact that $\Sigma_t$ is endogenous and we do not know its differentiability. We start with the following result which provides estimates for a continuous diffusion matrix.

\begin{lemma}\label{lem:prescribed-mobility}
Suppose that Assumption~\ref{ass:hessian} holds and that for some $T>0$,
$A\in C([0,T];\Spd)$ satisfies
$r\Id\preceq A_t\preceq R\Id$ for some $0<r\leq R<\infty$.
Let $X_0$ have an initial probability density $q_0$ with
$\Hcal(q_0\mid\pi)<\infty$, independently of the Brownian motion.
Then the equation
\begin{equation}\label{eq:prescribed-sde}
\dd X_t=-A_t\nabla U(X_t)\,\dd t+\sqrt{2A_t}\,\dd B_t
\end{equation}
has a unique strong solution on $[0,T]$. Denote its density at time $t$
by $q_t$. The target density $\pi$ is stationary: if $q_s=\pi$ at a
starting time $s$, then $q_t=\pi$ for every $t\in[s,T]$. Moreover,
\begin{equation}\label{eq:prescribed-entropy-contraction}
\Hcal(q_t\mid\pi)
\leq e^{-2\alpha r(t-s)}\Hcal(q_s\mid\pi),
\qquad 0\leq s\leq t\leq T.
\end{equation}
The function $t\mapsto\Hcal(q_t\mid\pi)$ is continuous on $[0,T]$,
including the initial time.
\end{lemma}
\begin{proof}
Lemma~\ref{lem:entropy-covariance} gives a finite second moment for
$q_0$. The coefficients in \eqref{eq:prescribed-sde} are globally
Lipschitz in space and have at most linear growth, so the equation
has a unique strong solution on $[0,T]$. Uniform ellipticity gives
a density $q_t$ at every positive time.

The associated Fokker--Planck equation is
\[
\partial_t q_t
=\nabla\cdot\bigl(A_t(\nabla q_t+q_t\nabla U)\bigr).
\]
Since $\nabla\pi+\pi\nabla U=0$, the constant curve $q_t=\pi$
solves this equation. 

Uniqueness for the Fokker--Planck equation
associated with the globally Lipschitz SDE therefore proves
stationarity. The Markov transition kernels preserve $\pi$, so
data processing gives
\begin{equation}\label{eq:data-processing-no-fisher}
\Hcal(q_t\mid\pi)\leq\Hcal(q_s\mid\pi),
\qquad 0\leq s\leq t\leq T.
\end{equation}
For $\delta>0$, set
\[
z_\delta=\int\min\{q_0,(2\delta)^{-1}\pi\}\,\dd x,
\qquad
q_0^\delta
=\frac{\min\{q_0,(2\delta)^{-1}\pi\}}{z_\delta}.
\]
Then $z_\delta\to1$ as $\delta\downarrow0$, and for all sufficiently
small $\delta$,
\[
0\leq\frac{q_0^\delta}{\pi}\leq\delta^{-1}.
\]
Moreover, truncation and normalization give
\[
q_0^\delta\longrightarrow q_0\quad\text{in }L^1,
\qquad
\Hcal(q_0^\delta\mid\pi)
\longrightarrow\Hcal(q_0\mid\pi).
\]
Let $q_t^\delta$ be the density evolved from $q_0^\delta$ using
the same prescribed matrix $A_t$, and write $v_t^\delta=q_t^\delta/\pi$.
It satisfies
\[
\partial_t v_t^\delta
=\frac1\pi\nabla\cdot(\pi A_t\nabla v_t^\delta).
\]

The maximum principle gives $0\leq v_t^\delta\leq\delta^{-1}$.
Standard energy estimates justify testing the weak equation with
$\log(v_t^\delta+\varepsilon)$. Integrating in time and letting
$\varepsilon\downarrow0$ shows that
$t\mapsto\Hcal(q_t^\delta\mid\pi)$ is absolutely continuous, with
\[
\frac{\dd}{\dd t}\Hcal(q_t^\delta\mid\pi)
=-\int
\frac{\langle\nabla v_t^\delta,A_t\nabla v_t^\delta\rangle}
     {v_t^\delta}\,\dd\pi
\leq-2\alpha r\,\Hcal(q_t^\delta\mid\pi)
\]
for almost every $t$. The inequality follows from $A_t\succeq r\Id$
and the logarithmic Sobolev inequality for $\pi$; see \cite{BGL2014}.
Gr\"onwall's inequality yields
\[
\Hcal(q_t^\delta\mid\pi)
\leq e^{-2\alpha r(t-s)}\Hcal(q_s^\delta\mid\pi),
\qquad 0\leq s\leq t\leq T.
\]

Let $\bar X$ solve \eqref{eq:prescribed-sde} with initial density
$\pi$, so that $\bar X_t$ has density $\pi$ for every $t$.
Write $v_t=q_t/\pi$. Changing the initial density gives
\[
v_t^\delta(\bar X_t)
=\E\bigl[v_0^\delta(\bar X_0)\mid\bar X_t\bigr],
\qquad
v_t(\bar X_t)
=\E\bigl[v_0(\bar X_0)\mid\bar X_t\bigr].
\]
Conditional Jensen's inequality therefore yields
\[
\sup_{0\leq t\leq T}\|q_t^\delta-q_t\|_{L^1}
\leq\E\bigl|v_0^\delta(\bar X_0)-v_0(\bar X_0)\bigr|
\longrightarrow0.
\]

Set $\Phi(z)=z\log z-z+1$, with $\Phi(0)=1$.
Since $v_0^\delta\leq2v_0$ for sufficiently small $\delta$,
both $\Phi(v_0^\delta(\bar X_0))$ and $\Phi(v_0(\bar X_0))$
are bounded by the integrable random variable
\[
G=1+\Phi(2v_0(\bar X_0)).
\]
Conditional Jensen's inequality gives
\[
\Phi(v_t^\delta(\bar X_t))
\leq\E\bigl[G\mid\bar X_t\bigr],
\]
and the same bound holds with $v_t^\delta$ replaced by $v_t$.
Consequently, for every Borel set $E\subset\R^d$ and $M>0$,
\[
\E\left[
\Phi(v_t^\delta(\bar X_t))
\mathbf1_{\{\bar X_t\in E\}}
\right]
\leq M\pi(E)+\E\left[G\mathbf1_{\{G>M\}}\right].
\]
Thus the entropy densities $\Phi(v_t^\delta)$ and $\Phi(v_t)$
are uniformly integrable under $\pi$, uniformly in $t$ and $\delta$.
Together with the uniform $L^1$ convergence, Vitali's argument gives
\[
\sup_{0\leq t\leq T}
\left|\Hcal(q_t^\delta\mid\pi)-\Hcal(q_t\mid\pi)\right|
\longrightarrow0.
\]
The limiting entropy is therefore continuous on $[0,T]$.
Passing to the limit in the regularized entropy bound gives
\[
\Hcal(q_t\mid\pi)
\leq e^{-2\alpha r(t-s)}\Hcal(q_s\mid\pi),
\qquad 0\leq s\leq t\leq T.
\]
\end{proof}
We now prove Proposition~\ref{prop:wellposedness}. 
\begin{proof}[Proof of Proposition~\ref{prop:wellposedness}]
Let $\rho_-$ and $\rho_+$ be as in \eqref{eq:main-constants}.
Fix $T>0$ and set
\[
\mathcal A_T=\{A\in C([0,T];\mathbb S^d):
 A_0=\Sigma_0,\quad \rho_-\Id\preceq A_t\preceq\rho_+\Id
 \text{ for all }t\in[0,T]\}.
\]
For $A\in\mathcal A_T$, solve \eqref{eq:prescribed-sde} strongly with
the prescribed initial variable $X_0$, denote its density by $q_t^A$,
and set $\Phi(A)_t=\Cov(q_t^A)$. Lemma~\ref{lem:prescribed-mobility}
gives
\[
\Hcal(q_t^A\mid\pi)\leq\Hcal(q_s^A\mid\pi)\leq\Hcal_0,
\qquad 0\leq s\leq t\leq T.
\]
Applying Lemma~\ref{lem:entropy-covariance} with $\eta=\alpha/4$ and
using \eqref{eq:gaussian-envelopes} gives
\[
\E|X_t^A-x_*|^2\leq\rho_+,
\qquad
\rho_-\Id\preceq\Phi(A)_t\preceq\rho_+\Id.
\]
The same bounds at $t=0$ apply to $p_0$, so the constant path
$A_t=\Sigma_0$ belongs to $\mathcal A_T$. Moreover, the prescribed SDE
and the second-moment bound give
$\E|X_t^A-X_s^A|^2\leq C(|t-s|+|t-s|^2)$.
Thus $X^A$ is continuous in $L^2$, and hence $t\mapsto\Phi(A)_t$
is continuous. Since $\Phi(A)_0=\Sigma_0$, the map $\Phi$ sends
$\mathcal A_T$ into itself.

Equip $\mathcal A_T$ with the complete metric
\[
d_\lambda(A,\widetilde A)
=\sup_{0\leq t\leq T}e^{-\lambda t}\opnorm{A_t-\widetilde A_t},
\]
which is equivalent to the uniform metric on $[0,T]$.
For two input paths, use the same $X_0$ and Brownian motion, and set
$u(t)=\E|X_t^A-X_t^{\widetilde A}|^2$. By It\^o's formula,
\[
u'(t)\leq a\,u(t)+b\,\opnorm{A_t-\widetilde A_t}^2,\qquad u(0)=0.
\]
Here $a,b$ depend only on $d,\beta,\rho_-,\rho_+$, since the matrix
square root is Lipschitz on the covariance band and
$\E|\nabla U(X_t^{\widetilde A})|^2\leq\beta^2\rho_+$.
Cauchy--Schwarz applied to the centered variables gives
$\opnorm{\Phi(A)_t-\Phi(\widetilde A)_t}\leq2\sqrt{\rho_+u(t)}$.
Integrating the differential inequality with weight $e^{-2\lambda t}$
therefore yields
\begin{equation}\label{eq:covariance-fixed-point-estimate}
d_\lambda(\Phi(A),\Phi(\widetilde A))
\leq 2\sqrt{\frac{\rho_+b}{2\lambda-a}}\,
d_\lambda(A,\widetilde A),
\qquad 2\lambda>a.
\end{equation}
Choosing $2\lambda>a+4\rho_+b$ gives a contraction. Its unique fixed
point is the covariance path of the desired solution on $[0,T]$.
Since $T$ is arbitrary and the fixed points agree on overlapping
intervals, this gives a global strong solution satisfying
\eqref{eq:unconditional-moment-band}.

For any other solution with a continuous $\mathcal P_2$-valued law,
the covariance is continuous and initially positive definite. On every
compact interval before its first singular time, the same two lemmas
give $\rho_-\Id\preceq\Sigma_t\preceq\rho_+\Id$. By continuity, the
covariance therefore stays positive definite and belongs to
$\mathcal A_T$ on every finite interval. Uniqueness of the fixed point
and pathwise uniqueness for the prescribed SDE give global uniqueness.

The uniform ellipticity and localization give a positive density for every
$t>0$. Applying It\^o's formula to the first and second moments,
justified by stopping and the second-moment bound, gives
\eqref{eq:unconditional-mean-ode} and
\eqref{eq:unconditional-covariance-ode}.
Their right-hand sides are continuous because $X_t$ is continuous in
$L^2$ and $\nabla U$ is Lipschitz. Hence $m_t$ and $\Sigma_t$ are $C^1$,
with right derivatives at zero.
Applying It\^o's formula to compactly supported smooth test functions
also gives the distributional Fokker--Planck equation.

Since $\E[X_t-m_t]=0$, we may replace $\nabla U(X_t)$ by
$\nabla U(X_t)-\nabla U(m_t)$ in the definition of $C_t$.
The Lipschitz bound on $\nabla U$ and the covariance equation then give
\begin{equation}\label{eq:unconditional-covariance-derivative-bound}
\|C_t\|_{\rm op}
\leq\beta\E|X_t-m_t|^2\leq\beta\rho_+,
\qquad
\|\dot\Sigma_t\|_{\rm op}\leq2\rho_+(1+\beta\rho_+).
\end{equation}
These bounds require no initial Fisher-information assumption.

Finally, Lemma~\ref{lem:prescribed-mobility} with $A_t=\Sigma_t$ and
$q_t=p_t$ gives continuity and monotonicity of the entropy on every
finite interval.
\end{proof}

\subsection{Decay of the weighted Fisher information}
\label{ssec:proved-positive-time-chain-rules}

For a probability density $p$ and $A\in\Spd$, define
\[
I_A(p\mid\pi)
=4\int_{\R^d}
\left\langle
\nabla\sqrt{\frac p\pi},A\nabla\sqrt{\frac p\pi}
\right\rangle\,\dd\pi
\]
when $\sqrt{p/\pi}\in W^{1,2}(\pi)$, and set $I_A(p\mid\pi)=+\infty$
otherwise. The gradients are understood weakly. For smooth positive
densities, this agrees with \eqref{eq:weighted-fisher}.

Let $p_t$ be the Kalman--Langevin density of
Proposition~\ref{prop:wellposedness}, and let $\Sigma_t=\Cov(p_t)$.
The generator of \eqref{eq:kalman-sde} is
\begin{equation}\label{eq:generator}
L_tf=\tr(\Sigma_t\nabla^2f)-\langle\Sigma_t\nabla U,\nabla f\rangle.
\end{equation}
For smooth test functions $f,g:\R^d\to\R$, define
\begin{align}
\Gamma_1^t(f,g)
&=\tfrac12\bigl(L_t(fg)-fL_tg-gL_tf\bigr)
=\langle\nabla f,\Sigma_t\nabla g\rangle,
\label{eq:gamma-one}\\
\Gamma_2^t(f,f)
&=\tfrac12L_t\Gamma_1^t(f,f)-\Gamma_1^t(f,L_tf).
\label{eq:gamma-two}
\end{align}
For each fixed $t$, the Bochner identity \cite{BGL2014}, applied after
the change of variables $x=\Sigma_t^{1/2}y$, gives
\begin{equation}\label{eq:gamma-two-formula}
\Gamma_2^t(f,f)
=\|\Sigma_t^{1/2}\nabla^2f\,\Sigma_t^{1/2}\|_F^2
+\langle\nabla f,\Sigma_t\nabla^2U\,\Sigma_t\nabla f\rangle.
\end{equation}

\begin{corollary}\label{cor:kl-chain-rules}
Suppose that Assumption~\ref{ass:hessian} holds and that
$\Hcal_0=\Hcal(p_0\mid\pi)<\infty$. Write $f_t=\log(p_t/\pi)$.
Then the following hold.
\begin{enumerate}[label=\textup{(\alph*)}]
\item For every $0\leq a\leq b<\infty$,
\begin{equation}\label{eq:kl-entropy-identity}
\Hcal(p_b\mid\pi)-\Hcal(p_a\mid\pi)
=-\int_a^b I_{\Sigma_t}(p_t\mid\pi)\,\dd t.
\end{equation}

\item The weighted Fisher information is finite at every positive time
and locally absolutely continuous on $(0,\infty)$. Moreover,
\begin{equation}\label{eq:kl-smoothing}
I_{\Sigma_t}(p_t\mid\pi)
\leq \frac1t
\exp\!\left(\frac{2\rho_+(1+\beta\rho_+)}{\rho_-}\,t\right)
\Hcal_0,\qquad t>0.
\end{equation}

\item For almost every $t>0$,
\begin{align}
\frac{\dd}{\dd t}I_{\Sigma_t}(p_t\mid\pi)
&=-2\int\Gamma_2^t(f_t,f_t)p_t\,\dd x
+\int\langle\nabla f_t,\dot\Sigma_t\nabla f_t\rangle p_t\,\dd x
\label{eq:weighted-fisher-identity}\\
&\leq-\int\left\langle\nabla f_t,
\bigl(2\Sigma_t\nabla^2U\,\Sigma_t-\dot\Sigma_t\bigr)
\nabla f_t\right\rangle p_t\,\dd x.
\label{eq:weighted-master}
\end{align}
Both terms on the right-hand side of \eqref{eq:weighted-fisher-identity}
are integrable on every compact time interval in $(0,\infty)$.
\end{enumerate}
\end{corollary}

\begin{proof}
Write $h_t=p_t/\pi$, so that $\partial_t h_t=L_th_t$ and $L_t$ is
symmetric in $L^2(\pi)$. Proposition~\ref{prop:wellposedness} and
\eqref{eq:unconditional-covariance-derivative-bound} give
\[
\opnorm{\Sigma_t^{-1/2}\dot\Sigma_t\Sigma_t^{-1/2}}
\leq \frac{2\rho_+(1+\beta\rho_+)}{\rho_-}.
\]
Uniform ellipticity and interior parabolic regularity give a positive,
locally $C^{1,2}$ representative of $h$ on $(0,\infty)\times\R^d$
\cite{Friedman1964ChainRules}.

For part~\textup{(a)}, take smooth spatial cutoffs $0\leq\chi_R\uparrow1$
equal to one on $|x|\leq R$ and zero on $|x|\geq2R$. Since $\Sigma_t$
is bounded and $\nabla U$ has linear growth, the cutoffs can be chosen
so that
\[
|L_t\chi_R|\leq C\mathbf1_{\{R\leq|x|\leq2R\}}.
\]
For a convex $C^2$ function $\Phi$, the chain rule gives
\[
(\partial_t-L_t)\Phi(h_t)
=-\Phi''(h_t)\langle\nabla h_t,\Sigma_t\nabla h_t\rangle.
\]
Take convex truncations $\Phi_n$ of linear growth with
$\Phi_n(1)=\Phi_n'(1)=0$ and $\Phi_n''(z)\uparrow1/z$ for $z>0$.
Integrate the identity against $\chi_R\,\dd\pi$ on $[a,b]$, with $a>0$.
For fixed $n$, the cutoff error tends to zero as $R\to\infty$ since
$0\leq\Phi_n(h_t)\leq C_n(1+h_t)$. Letting $n\to\infty$ gives
\eqref{eq:kl-entropy-identity} by monotone convergence.
Entropy continuity at zero extends the identity to $a=0$.

For parts~\textup{(b)} and~\textup{(c)}, set
\[
G_t=\Gamma_1^t(f_t,f_t),\qquad
F(t)=\int G_t p_t\,\dd x=I_{\Sigma_t}(p_t\mid\pi).
\]
Since $\partial_t f_t=L_tf_t+G_t$, the product rule gives
\[
(\partial_t-L_t)(h_tG_t)
=-2h_t\Gamma_2^t(f_t,f_t)
+h_t\langle\nabla f_t,\dot\Sigma_t\nabla f_t\rangle.
\]
To justify this identity, let $f^\varepsilon$ be a spatial
mollification of $f$ and set
\[
r^\varepsilon
=\partial_t f^\varepsilon-L_t f^\varepsilon
-\Gamma_1^t(f^\varepsilon,f^\varepsilon).
\]
The second-order part of $L_t$ commutes with spatial mollification
because $\Sigma_t$ is independent of $x$. Since the drift is $C^1$
in space and $f$ is locally $C^{1,2}$, both $r^\varepsilon$ and
$\nabla r^\varepsilon$ converge locally uniformly to zero for $t>0$.
Applying the product rule to
$e^{f^\varepsilon}\Gamma_1^t(f^\varepsilon,f^\varepsilon)$
and passing to the limit gives the displayed identity in distributions.

Integrate against $\chi_R\,\dd\pi$ over $[s,b]$, where $s>0$ and
$F(s)<\infty$. The cutoff error tends to zero because
\[
\left|\int_s^b\!\int (L_t\chi_R)G_t p_t\,\dd x\,\dd t\right|
\leq C\int_s^b\!\int_{\{|x|\geq R\}}G_t p_t\,\dd x\,\dd t
\longrightarrow0
\]
by part~\textup{(a)}. The covariance derivative bound gives
\[
|\langle\nabla f_t,\dot\Sigma_t\nabla f_t\rangle|
\leq \frac{2\rho_+(1+\beta\rho_+)}{\rho_-}\,G_t.
\]
Since $\Gamma_2^t(f_t,f_t)\geq0$ by \eqref{eq:gamma-two-formula},
monotone convergence on the left and dominated convergence on the
right give
\[
F(b)+2\int_s^b\!\int\Gamma_2^t(f_t,f_t)p_t\,\dd x\,\dd t
=F(s)+\int_s^b\!\int
\langle\nabla f_t,\dot\Sigma_t\nabla f_t\rangle p_t\,\dd x\,\dd t
<\infty.
\]
Part~\textup{(a)} allows $s$ with $F(s)<\infty$ to be chosen
arbitrarily close to zero. Hence $F$ is finite at every positive time
and locally absolutely continuous on $(0,\infty)$.
Differentiation gives \eqref{eq:weighted-fisher-identity}. Dropping the
Hessian-square term in \eqref{eq:gamma-two-formula} gives
\eqref{eq:weighted-master}.

In particular,
\[
F'(t)\leq\frac{2\rho_+(1+\beta\rho_+)}{\rho_-}\,F(t)
\qquad\text{for almost every }t>0.
\]
By Gr\"onwall's inequality, for $0<s<t$,
\[
F(t)\leq
\exp\!\left(\frac{2\rho_+(1+\beta\rho_+)}{\rho_-}(t-s)\right)F(s).
\]
Integrating in $s$ and using part~\textup{(a)} gives
\[
tF(t)\leq
\exp\!\left(\frac{2\rho_+(1+\beta\rho_+)}{\rho_-}t\right)
\bigl(\Hcal_0-\Hcal(p_t\mid\pi)\bigr),
\]
which proves \eqref{eq:kl-smoothing}.
\end{proof}

\begin{proposition}\label{prop:langevin-fisher}
Under Assumption~\ref{ass:hessian}, the ordinary Langevin density $q_t$
satisfies
\begin{equation}\label{eq:langevin-fisher}
I(q_t\mid\pi)\leq e^{-2\alpha(t-a)}I(q_a\mid\pi),
\qquad t\geq a,
\end{equation}
whenever $I(q_a\mid\pi)<\infty$. In particular, one may take $a=0$
for finite initial Fisher information.
\end{proposition}

\begin{proof}
For the ordinary Langevin generator, the diffusion matrix is $\Id$ and
the Bochner formula gives
\[
\Gamma_2(f,f)=\|\nabla^2f\|_F^2
+\langle\nabla f,\nabla^2U\nabla f\rangle
\geq\alpha|\nabla f|^2.
\]
For smooth data, the Fisher identity with constant diffusion matrix
therefore gives
$\frac{\dd}{\dd t}I(q_t\mid\pi)\leq-2\alpha I(q_t\mid\pi)$.
Integration and the standard semigroup approximation for initial data
of finite Fisher information give \eqref{eq:langevin-fisher}
\cite{BGL2014}.
\end{proof}

\subsection{Controlling the covariance drift by Fisher information}
For a probability density $p$ with finite second moment and
$I(p\mid\pi)<\infty$, we define the cross-covariance between the
position and the relative score, and its expression in the coordinates
in which $p$ has identity covariance, by
\begin{equation}\label{eq:defect-definition}
D_p:=\int(x-m_p)\left(\nabla\log\frac p\pi\right)^\top p\,\dd x,
\qquad B_p:=\Sigma_p^{-1/2}D_p\Sigma_p^{1/2}.
\end{equation}
Both matrices vanish at $p=\pi$. The next lemma shows that $D_{p_t}$
drives the evolution of the covariance and that $B_{p_t}$ is controlled
by the weighted Fisher information.

\begin{lemma}\label{lem:defect}
Let $p_t$ be the Kalman--Langevin density of
Proposition~\ref{prop:wellposedness}. For every $t>0$, the matrices
$D_{p_t}$ and $B_{p_t}$ are well defined, the integrals below converge
absolutely, and
\begin{align}
\int(x-m_t)\nabla U(x)^\top p_t(x)\,\dd x&=\Id+D_{p_t},
\label{eq:defect-integration}\\
\dot\Sigma_t&=-D_{p_t}\Sigma_t-\Sigma_tD_{p_t}^\top.
\label{eq:covariance-defect}
\end{align}
Moreover,
\begin{equation}\label{eq:normalized-defect-bound}
\opnorm{B_{p_t}}\leq\sqrt{I_{\Sigma_t}(p_t\mid\pi)}.
\end{equation}
Consequently,
\begin{align}
\opnorm{\Sigma_t^{-1/2}\dot\Sigma_t\Sigma_t^{-1/2}}
&\leq2\sqrt{I_{\Sigma_t}(p_t\mid\pi)},
\label{eq:relative-covariance-derivative}\\
\opnorm{\dot\Sigma_t}&\leq2\opnorm{\Sigma_t}
\sqrt{I_{\Sigma_t}(p_t\mid\pi)}.
\label{eq:covariance-derivative}
\end{align}
\end{lemma}
\begin{proof}
Fix $t>0$ and write $f_t=\log(p_t/\pi)$. By
Corollary~\ref{cor:kl-chain-rules}\textup{(b)} and the covariance
bounds of Proposition~\ref{prop:wellposedness},
\[
I(p_t\mid\pi)\leq\rho_-^{-1}I_{\Sigma_t}(p_t\mid\pi)<\infty.
\]
The Cauchy--Schwarz inequality then gives
\[
\int|x-m_t|\,|\nabla f_t|\,p_t\,\dd x
\leq\left(\int|x-m_t|^2p_t\,\dd x\right)^{1/2}
I(p_t\mid\pi)^{1/2}<\infty,
\]
so $D_{p_t}$ and $B_{p_t}$ are well defined. The second-moment bound
and the linear growth of $\nabla U$ give
$\int|x-m_t|\,|\nabla U|\,p_t\,\dd x<\infty$, so the left-hand side of
\eqref{eq:defect-integration} converges absolutely.

We first prove \eqref{eq:defect-integration}. As recalled in the proof
of Corollary~\ref{cor:kl-chain-rules}, $p_t$ is positive and
continuously differentiable in space, with
$\nabla p_t=p_t(\nabla f_t-\nabla U)$. The two bounds above therefore give
\begin{equation}\label{eq:cr-covariance-gradient-integrability}
\int|x-m_t|\,|\nabla p_t|\,\dd x<\infty.
\end{equation}
Let $0\leq\chi_R\leq1$ be smooth cutoffs equal to one on $|x|\leq R$,
zero on $|x|\geq2R$, and satisfying $|\nabla\chi_R|\leq2/R$.
Integration by parts gives
\[
\int\chi_R(x)(x-m_t)\nabla p_t(x)^\top\,\dd x
=-\left(\int\chi_Rp_t\,\dd x\right)\Id
-\int(x-m_t)\nabla\chi_R(x)^\top p_t(x)\,\dd x.
\]
The last integrand is supported in $\{R\leq|x|\leq2R\}$, where
$|x-m_t|\,|\nabla\chi_R|\leq 4+2|m_t|/R$, so the last integral tends to
zero as $R\to\infty$. Dominated convergence, justified by
\eqref{eq:cr-covariance-gradient-integrability}, yields
\[
\int(x-m_t)\nabla p_t(x)^\top\,\dd x=-\Id.
\]
Substituting $\nabla p_t=p_t(\nabla f_t-\nabla U)$ gives
\eqref{eq:defect-integration}.

In the notation of \eqref{eq:unconditional-covariance-ode},
\eqref{eq:defect-integration} reads $C_t=\Id+D_{p_t}$. Substituting
this identity into \eqref{eq:unconditional-covariance-ode} gives
\begin{align*}
\dot\Sigma_t
&=2\Sigma_t-(\Id+D_{p_t})\Sigma_t-\Sigma_t(\Id+D_{p_t})^\top\\
&=-D_{p_t}\Sigma_t-\Sigma_tD_{p_t}^\top,
\end{align*}
which is \eqref{eq:covariance-defect}. To prove
\eqref{eq:normalized-defect-bound}, set
\[
Z=\Sigma_t^{-1/2}(X_t-m_t),\qquad
G=\Sigma_t^{1/2}\nabla f_t(X_t).
\]
The normalization of $Z$ gives
\[
\E[ZZ^\top]=\Sigma_t^{-1/2}\Sigma_t\Sigma_t^{-1/2}=\Id.
\]
Also, by the definitions of $G$ and $B_{p_t}$,
\[
\E|G|^2=I_{\Sigma_t}(p_t\mid\pi),\qquad
\E[ZG^\top]=\Sigma_t^{-1/2}D_{p_t}\Sigma_t^{1/2}=B_{p_t}.
\]
For any unit vectors $u,v$, the Cauchy--Schwarz inequality gives
\begin{align*}
|u^\top B_{p_t}v|
&=\bigl|\E[(u^\top Z)(v^\top G)]\bigr|\\
&\leq\sqrt{\E[(u^\top Z)^2]}\sqrt{\E[(v^\top G)^2]}\\
&\leq\sqrt{\E|G|^2}
=\sqrt{I_{\Sigma_t}(p_t\mid\pi)}.
\end{align*}
Here $\E[(u^\top Z)^2]=1$ and $(v^\top G)^2\leq|G|^2$.
Since $\opnorm{B_{p_t}}=\sup_{|u|=|v|=1}|u^\top B_{p_t}v|$,
this proves \eqref{eq:normalized-defect-bound}.
Finally, multiplying \eqref{eq:covariance-defect} on the left and
right by $\Sigma_t^{-1/2}$ yields
\begin{align*}
\Sigma_t^{-1/2}\dot\Sigma_t\Sigma_t^{-1/2}
&=-\Sigma_t^{-1/2}D_{p_t}\Sigma_t^{1/2}
  -\Sigma_t^{1/2}D_{p_t}^\top\Sigma_t^{-1/2}\\
&=-(B_{p_t}+B_{p_t}^\top).
\end{align*}
Since $\opnorm{B_{p_t}^\top}=\opnorm{B_{p_t}}$, the triangle inequality
gives
\[
\opnorm{\Sigma_t^{-1/2}\dot\Sigma_t\Sigma_t^{-1/2}}
\leq2\opnorm{B_{p_t}}
\leq2\sqrt{I_{\Sigma_t}(p_t\mid\pi)},
\]
which proves \eqref{eq:relative-covariance-derivative}. For the bound
on $\dot\Sigma_t$, write
\[
\dot\Sigma_t
=\Sigma_t^{1/2}
\bigl(\Sigma_t^{-1/2}\dot\Sigma_t\Sigma_t^{-1/2}\bigr)
\Sigma_t^{1/2}.
\]
Taking operator norms gives
\[
\opnorm{\dot\Sigma_t}
\leq\opnorm{\Sigma_t}
\opnorm{\Sigma_t^{-1/2}\dot\Sigma_t\Sigma_t^{-1/2}}
\leq2\opnorm{\Sigma_t}\sqrt{I_{\Sigma_t}(p_t\mid\pi)},
\]
which completes the proof.
\end{proof}

\begin{proposition}\label{prop:closed}
Along the Kalman--Langevin density of
Proposition~\ref{prop:wellposedness}, the function
$t\mapsto I_{\Sigma_t}(p_t\mid\pi)$ is locally absolutely continuous on
$(0,\infty)$ and, for almost every $t>0$,
\begin{equation}\label{eq:closed-fisher}
\frac{\dd}{\dd t}I_{\Sigma_t}(p_t\mid\pi)
\leq-2\left(\mu(\Sigma_t)
-\sqrt{I_{\Sigma_t}(p_t\mid\pi)}\right)
I_{\Sigma_t}(p_t\mid\pi).
\end{equation}
\end{proposition}
\begin{proof}
By \eqref{eq:weighted-master}, for almost every $t>0$,
\begin{align}
\frac{\dd}{\dd t}I_{\Sigma_t}(p_t\mid\pi)
\leq-\int\left\langle\nabla\log\frac{p_t}{\pi},
\bigl(2\Sigma_t\nabla^2U\Sigma_t-\dot\Sigma_t\bigr)
\nabla\log\frac{p_t}{\pi}\right\rangle p_t\,\dd x.\nonumber
\end{align}
For the right hand side, congruence by $\Sigma_t^{-1/2}$, using the definition of $\mu$, and applying the bound in
\eqref{eq:relative-covariance-derivative}, we get
\begin{align*}
&\Sigma_t^{-1/2}
\bigl(2\Sigma_t\nabla^2U(x)\Sigma_t-\dot\Sigma_t\bigr)
\Sigma_t^{-1/2}\\
&\qquad\succeq
2\left(\mu(\Sigma_t)-\sqrt{I_{\Sigma_t}(p_t\mid\pi)}\right)\Id.
\end{align*}
Undo the congruence and insert the resulting matrix lower bound to the right hand side, we get the desired upper bound. The local absolute continuity follows from
Corollary~\ref{cor:kl-chain-rules}.
\end{proof}

\subsection{Curvature and equilibrium bounds}
\begin{lemma}\label{lem:mu-properties}
Under Assumption~\ref{ass:hessian},
\begin{equation}\label{eq:mu-basic-bounds}
\alpha\lambda_{\min}(\Sigma)\leq\mu(\Sigma)
\leq\beta\lambda_{\min}(\Sigma).
\end{equation}
In addition, for all $\Sigma,\widetilde\Sigma\in\Spd$,
\begin{equation}\label{eq:mu-lipschitz}
|\mu(\Sigma)-\mu(\widetilde\Sigma)|
\leq\beta\opnorm{\Sigma-\widetilde\Sigma}.
\end{equation}
\end{lemma}
\begin{proof}
Congruence of the Hessian bounds gives
$\alpha\Sigma\preceq\Sigma^{1/2}\nabla^2U(x)\Sigma^{1/2}
\preceq\beta\Sigma$, proving \eqref{eq:mu-basic-bounds}.
For fixed $x$ put $H=\nabla^2U(x)$. The matrices
$\Sigma^{1/2}H\Sigma^{1/2}$ and $H^{1/2}\Sigma H^{1/2}$ have the same
eigenvalues, as the products $KK^\top$ and $K^\top K$ with
$K=\Sigma^{1/2}H^{1/2}$. Weyl's inequality therefore gives
\[
|\lambda_{\min}(H^{1/2}\Sigma H^{1/2})
-\lambda_{\min}(H^{1/2}\widetilde\Sigma H^{1/2})|
\leq\beta\opnorm{\Sigma-\widetilde\Sigma}.
\]
Taking the infimum over $x$ preserves this common Lipschitz constant.
\end{proof}

\subsection{Proof of the main theorem}\label{ss:maintheoremproof}
Before proving the main theorem, we establish a lemma for absolutely
continuous functions. We will use it to show that once the weighted
Fisher information is sufficiently small, it remains so at all
later times.
\begin{lemma}
\label{lem:barrier}
Let $F:[s,\infty)\to[0,\infty)$ be locally absolutely continuous and let
$\phi:[0,\infty)\to\R$ be continuous. Suppose
$F'(t)\leq\phi(F(t))$ for almost every $t\geq s$.
If $b>0$, $\phi(b)<0$, and $F(s)\leq b$, then $F(t)\leq b$ for all $t\geq s$.
\end{lemma}
\begin{proof}
Since $\phi(b)<0$, set $c=-\phi(b)/2>0$. Since $\phi$ is continuous, there exists
$\delta>0$ such that
\[
\phi(r)\leq-c\qquad\text{for }b\leq r\leq b+\delta.
\]
Thus, whenever $F$ remains in this interval of values, its derivative
is at most $-c$ almost everywhere.

Suppose that $F(t_1)>b$ at some $t_1>s$.
Since $F(s)\leq b$ and $F$ is continuous, it must equal $b$ at least
once before $t_1$. Let
\[
t_0=\max\{u\in[s,t_1]:F(u)=b\}.
\]
This maximum exists because the set is nonempty and closed.
Then $F(t_0)=b$ and $F(u)>b$ for every $u\in(t_0,t_1]$;
otherwise continuity would force another value $b$ after $t_0$.
By continuity at $t_0$, choose $t_2\in(t_0,t_1]$ sufficiently close
to $t_0$ that
\[
b<F(u)\leq b+\delta\qquad\text{for }t_0<u\leq t_2.
\]
Hence $F'(u)\leq\phi(F(u))\leq-c$ for almost every
$u\in(t_0,t_2)$. Absolute continuity now gives
\[
F(t_2)-F(t_0)
=\int_{t_0}^{t_2}F'(u)\,\dd u
\leq-c(t_2-t_0)<0.
\]
But $F(t_2)>b=F(t_0)$, so the left-hand side is positive.
This contradiction proves $F(t)\leq b$ for every $t\geq s$.
\end{proof}

\begin{proof}[Proof of Theorem~\ref{thm:main}]
Write $\Hcal_t=\Hcal(p_t\mid\pi)$.
By Proposition~\ref{prop:wellposedness}, the covariance path satisfies
$\rho_-\Id\preceq\Sigma_t\preceq\rho_+\Id$.
Applying Lemma~\ref{lem:prescribed-mobility} with $A_t=\Sigma_t$ and
$q_t=p_t$ gives
\[
\Hcal_t\leq e^{-2c_0(t-s)}\Hcal_s,
\qquad 0\leq s\leq t,
\]
where $c_0=\alpha\rho_-$.
Taking $s=0$ and applying Talagrand's inequality proves the entropy and
$W_2$ estimates in \textup{(i)}. The convergence in $W_2$ also implies
$m_t\to m_\pi$ and $\Sigma_t\to\Sigma_\pi$, which completes the proof of \textup{(i)}.

By Corollary~\ref{cor:kl-chain-rules}\textup{(b)}, the weighted Fisher
information is finite and locally absolutely continuous on $(0,\infty)$.
Proposition~\ref{prop:closed} gives \eqref{eq:closed-fisher} for almost
every $t>0$.

To prove \textup{(ii)}, we first find a positive time at which the
weighted Fisher information is at most $\overline{I}$.
Put $t_0=t_*-1\geq0$. The definition of $t_*$ gives
\[
\Hcal_{t_0}\leq\Hcal_0e^{-2c_0t_0}\leq\overline{I}.
\]
The entropy identity \eqref{eq:kl-entropy-identity}, which holds true at
$t_0=0$, gives
\begin{equation}\label{eq:integrated-fisher}
\int_{t_0}^{t_0+1}I_{\Sigma_s}(p_s\mid\pi)\,\dd s
=\Hcal_{t_0}-\Hcal_{t_0+1}\leq\overline{I}.
\end{equation}

Continuity of the Fisher information at positive times therefore gives
$s\in(t_0,t_0+1)$ with
$I_{\Sigma_s}(p_s\mid\pi)\leq\overline{I}$; in particular,
$0<s<t_*$.

We next show that the weighted Fisher information remains below
$\overline{I}$ and decays exponentially.
By \eqref{eq:mu-basic-bounds}, $\mu(\Sigma_t)\geq c_0$.
The closed inequality gives
\[
\frac{\dd}{\dd t}I_{\Sigma_t}(p_t\mid\pi)
\leq\phi\bigl(I_{\Sigma_t}(p_t\mid\pi)\bigr),
\qquad \phi(r)=-2(c_0-\sqrt r)r.
\]
Since $\sqrt{\overline{I}}=c_0/2$,
$\phi(\overline{I})=-c_0\overline{I}<0$.
Lemma~\ref{lem:barrier}, restarted at $s>0$, implies
$I_{\Sigma_t}(p_t\mid\pi)\leq\overline{I}$ for $t\geq s$.
On this region,
\[
\frac{\dd}{\dd t}I_{\Sigma_t}(p_t\mid\pi)
\leq-c_0I_{\Sigma_t}(p_t\mid\pi).
\]
Gr\"onwall and $s<t_*$ give \eqref{eq:transient-main} for $t\geq t_*$.
Fisher equivalence gives \eqref{eq:transient-ordinary}.

Finally, we improve the Fisher decay bound to the exponent
$2\mu(\Sigma_\pi)$, proving \textup{(iii)}.
For $t\geq t_*$, combining \eqref{eq:covariance-derivative} and the transient estimate, we get
\[
\opnorm{\dot\Sigma_t}
\leq2\rho_+\sqrt{\overline{I}}\,e^{-c_0(t-t_*)/2}
=\rho_+c_0e^{-c_0(t-t_*)/2}.
\]
Since $\Sigma_t\to\Sigma_\pi$, integration from $t$ to infinity yields
\begin{equation}\label{eq:covariance-tail}
\opnorm{\Sigma_t-\Sigma_\pi}\leq2\rho_+e^{-c_0(t-t_*)/2}.
\end{equation}
The global Lipschitz bound \eqref{eq:mu-lipschitz} consequently gives
\[
\mu(\Sigma_t)\geq\mu(\Sigma_\pi)-2\beta\rho_+e^{-c_0(t-t_*)/2},
\qquad
\sqrt{I_{\Sigma_t}(p_t\mid\pi)}
\leq\frac{c_0}{2}e^{-c_0(t-t_*)/2}.
\]
Plugging into \eqref{eq:closed-fisher} gives
\begin{align*}
\frac{\dd}{\dd t}I_{\Sigma_t}(p_t\mid\pi)
\leq\left[-2\mu(\Sigma_\pi)
+(4\beta\rho_++c_0)e^{-c_0(t-t_*)/2}\right]
I_{\Sigma_t}(p_t\mid\pi).
\end{align*}
The positive correction has integral at most $8\beta\rho_+/c_0+2$ on
$[t_*,\infty)$. Applying Gr\"onwall inequality and using
$I_{\Sigma_{t_*}}(p_{t_*}\mid\pi)\leq\overline{I}$, we prove
\eqref{eq:exact-exponent-bound}. Taking logarithms and using
$I(p_t\mid\pi)\leq\rho_-^{-1}I_{\Sigma_t}(p_t\mid\pi)$ proves the two limiting bounds. If a Fisher
information vanishes, the same Gr\"onwall argument applies directly without
division; logarithms are interpreted with $\log0=-\infty$.
\end{proof}

\bibliographystyle{plain}
\bibliography{ref}
\end{document}